\documentclass[11pt]{article}
\usepackage[T1]{fontenc}
\usepackage{lmodern}
\usepackage[utf8]{inputenc}
\usepackage[margin=1in]{geometry}
\usepackage{amsmath,amssymb,amsthm,booktabs,tabularx}
\usepackage{graphicx,bm,xcolor,float}
\usepackage{subcaption}
\let\articleincludegraphics\includegraphics
\newcommand{\safeincludegraphics}[2][]{%
  \IfFileExists{#2}{\articleincludegraphics[#1]{#2}}{%
    \fbox{\parbox[c][2cm][c]{0.70\linewidth}{\centering\small
      Figure file not supplied:\\\texttt{\detokenize{#2}}}}}}
\let\includegraphics\safeincludegraphics
\usepackage{setspace}
\usepackage[title]{appendix}
\let\articleappendices\appendices
\renewcommand{\appendices}{\clearpage\articleappendices}
\usepackage[noblocks]{authblk}
\usepackage[authoryear,round]{natbib}
\bibpunct{(}{)}{;}{a}{}{,}

\usepackage[colorlinks=true,breaklinks=true,bookmarks=true,urlcolor=blue,
  citecolor=blue,linkcolor=blue,bookmarksopen=false]{hyperref}

\IfFileExists{dsfont.sty}{\usepackage{dsfont}}{}
\providecommand{\mathds}[1]{\mathbf{#1}}

\theoremstyle{plain}
\newtheorem{theorem}{Theorem}[section]
\newtheorem{lemma}{Lemma}[section]
\newtheorem{proposition}{Proposition}[section]
\newtheorem{corollary}{Corollary}[section]
\theoremstyle{definition}
\newtheorem{definition}{Definition}[section]
\theoremstyle{remark}
\newtheorem{remark}{Remark}[section]
\numberwithin{equation}{section}

\newenvironment{hitemize}{\begin{itemize}}{\end{itemize}}
\makeatletter
\let\article@standardproof\proof
\renewcommand{\proof}{\@ifnextchar\bgroup{\article@legacyproof}{\article@standardproof}}
\newcommand{\article@legacyproof}[1]{\par\addvspace{0.5\baselineskip}\noindent{#1}\enspace\ignorespaces}
\makeatother
\newcommand{\Halmos}{\ifmmode\quad\square\else\unskip\nobreak\hfill\(\square\)\par\medskip\fi}

\newcommand{\EMAIL}[1]{\href{mailto:#1}{#1}}

\newcommand{\Ebf}{\mathbf{E}}

\newcommand{\T}{\mathcal{T}}
\newcommand{\rd}{\mathrm{d}}
\newcommand{\bbeta}{\pmb{\beta}}

\def\trieq{\triangleq}

\DeclareMathOperator*{\var}{Var}

\newcommand{\overbar}[1]{\mkern 1.5mu\overline{\mkern-1.5mu#1\mkern-1.5mu}\mkern 1.5mu}
\newcommand{\overtilde}[1]{\mkern 1.5mu\widetilde{\mkern-1.5mu#1\mkern-1.5mu}\mkern 1.5mu}

\title{Equilibrium Portfolio Selection for Smooth Ambiguity Preferences with CRRA Utilities\thanks{The work was supported by  
the National Natural Science Foundation of China (Grants 12371477, 12431017, 12471447).}}
\author[1]{Guohui Guan}
\author[2]{Zhentao Guo}
\author[3]{Jianming Xia}
\affil[1]{Center for Applied Statistics and School of Statistics, Renmin University of China, Beijing 100872, China\\\EMAIL{guangh@ruc.edu.cn}}
\affil[2]{School of Statistics, Renmin University of China, Beijing 100872, China\\\EMAIL{gzt@ruc.edu.cn}}
\affil[3]{State Key Laboratory of Mathematical Sciences, Academy of Mathematics and Systems Science, Chinese Academy of Sciences, Beijing 100190, China\\\EMAIL{xia@amss.ac.cn}}
\date{}

\begin{document}
\maketitle

\begin{abstract}
This paper studies open-loop equilibrium portfolio selection under smooth ambiguity preferences with CRRA utilities and Bayesian learning about an unknown asset drift.
Within the class of strategies affine in the posterior mean, we characterize equilibria through a three-dimensional nonlinear ODE system which we then reduce to a scalar Riccati equation by means of a time change and an invariant. An equilibrium exists and is unique if and only if the ambiguity parameter exceeds a threshold that decreases strictly with risk aversion. Greater ambiguity aversion reduces risky-asset exposure whenever the expected-utility problem over the remaining horizon is well-posed. When it is ill-posed, sufficiently strong ambiguity aversion can restore equilibrium existence, and the ordering of risky-asset exposures can reverse over time, as shown in a numerical example. We also show how posterior drift uncertainty affects equilibrium portfolio choice and its deviation from the expected-utility benchmark.
\end{abstract}



\section{Introduction}

Portfolio selection has been a central topic in finance since the pioneering contributions of \citet{samuelson1969lifetime} and \citet{merton1969lifetime,merton1971optimum}, which were developed under the assumption that the drift of risky asset prices is known. In practice, however, the drift is not directly observable. Investors therefore learn about the unknown drift from observed asset prices. This leads to portfolio selection problems under partial information, in which learning about the drift affects portfolio choice and may generate intertemporal hedging demands (see, e.g., {\citet{Lakner1995}, \citet{bjork2010optimal}, \citet{Hata2018}, and \citet{Bis2019}}).

Bayesian expected utility accounts for uncertainty about model parameters but does not distinguish ambiguity attitudes from risk attitudes. The distinction between risk and ambiguity highlighted by \citet{ellsberg1961risk} has motivated alternative preference models; see, for example, \citet{SG04}, \citet{epstein2003recursive}, and \citet{Klibanoff05}. We use the smooth ambiguity model of \citet{Klibanoff05}, which aggregates model-specific certainty equivalents through a second utility function. Consider a financial market with a zero risk-free interest rate and a risky asset with an unknown constant drift $Z$. At time $t$, the investor evaluates terminal wealth $X_T$ according to
\begin{equation}\label{equ:obj}
\mathbf{E}\left[
    \left.
    V\circ U^{-1}\left(
        \mathbf{E}\left[
            U(X_T)\mid Z,\mathcal{F}_t^S
        \right]
    \right)
    \right|
    \mathcal{F}_t^S
\right],
\end{equation}
where $\mathcal{F}_t^S$ denotes the information generated by observed asset prices. The inner utility $U$ captures risk aversion, while the curvature of $V\circ U^{-1}$ determines the investor's attitude toward ambiguity. Under a Gaussian prior for $Z$, the posterior distribution remains Gaussian. Both $U$ and $V$ are specified in CRRA form, with the risk aversion parameter $\gamma>0$ and the ambiguity parameter $\alpha\in\mathbb{R}$, respectively. 

In general, the conditional smooth ambiguity criterion in
\eqref{equ:obj} gives rise to a time-inconsistent portfolio
selection problem. Our work is most closely related to
\citet{guan2024equilibrium}, who study equilibrium portfolio
selection under smooth ambiguity preferences with Bayesian
learning. Under a Gaussian prior and a CARA--CARA specification
of $U$ and $V$, they obtain an explicit closed-loop equilibrium strategy.
The equilibrium dollar amount invested in the risky asset is
independent of wealth and inversely proportional to the risk
aversion coefficient. Their numerical results also suggest
that greater ambiguity aversion reduces risky-asset exposure. In this paper, we study open-loop equilibrium portfolio selection under a CRRA--CRRA specification of $U$ and $V$. The homogeneity of CRRA utilities allows us to characterize the equilibrium in terms of the fraction of wealth invested in the risky asset. Under the resulting strategy, wealth
remains strictly positive. Moreover, the CRRA--CRRA
specification allows for greater flexibility in modeling
ambiguity attitudes. In particular, the investor is ambiguity
averse, ambiguity neutral, or ambiguity seeking according to
whether $\alpha>\gamma$, $\alpha=\gamma$, or $\alpha<\gamma$,
respectively. It is therefore of interest to examine how risk
aversion affects the investor's response to ambiguity and
whether greater ambiguity aversion always reduces risky-asset
exposure.

Characterizing the equilibrium under CRRA--CRRA preferences
also poses new mathematical challenges. 
In \citet{guan2024equilibrium}, two ordinary differential
equations (ODEs) form a closed subsystem that is independent
of risk aversion, and the remaining coefficients can be
obtained by integration and substitution. In our setting,
three nonlinear ODEs are coupled, and both risk and ambiguity
parameters enter the equilibrium ODE system. Moreover, the
system contains a potentially singular denominator, which
may prevent a local solution from being extended to the
entire investment horizon. The solution method in
\citet{guan2024equilibrium} therefore cannot be applied directly.

Our main contributions are as follows.
\begin{enumerate}
\item[(i)]
Under CRRA--CRRA preferences, we characterize open-loop
equilibria within the class of strategies for which the
risky-asset fraction is affine in the posterior mean.
We establish that an equilibrium exists within this class
if and only if the three-dimensional nonlinear equilibrium
ODE system admits a solution on $[0,T]$. Whenever it exists,
the equilibrium is unique within this class, and the
equilibrium risky-asset fraction is proportional to the
posterior mean.

\item[(ii)]
In \citet{guan2024equilibrium}, the solvability condition is
independent of risk aversion. In our model, equilibrium existence
depends jointly on the risk and ambiguity parameters. By introducing
a suitable time change and identifying an invariant, we reduce
the three-dimensional nonlinear equilibrium ODE system to a
globally solvable scalar Riccati equation. Characterizing the
range of the inverse time change yields the necessary and
sufficient condition $\alpha>\alpha_T(\gamma)$, where the
threshold $\alpha_T(\gamma)<1$ is continuous and strictly
decreasing in $\gamma$. In particular, for $\alpha\geq1$,
an equilibrium exists for every $\gamma>0$ and every finite
investment horizon. Under ambiguity neutrality ($\alpha=\gamma$),
the condition reduces to $\gamma>\rho_T$, where $\rho_T$ is
the normalized investment horizon defined
in~\eqref{eq:normalized_horizon}. For $0<\gamma\leq\rho_T$,
the supremum of expected utility is infinite
\citep{LongoMainini2018,Bis2019}. Nevertheless, sufficiently
strong ambiguity aversion restores equilibrium existence.

\item[(iii)]
We establish comparative statics for the equilibrium risky-asset allocation with respect to
ambiguity preferences. The equilibrium portfolio
coefficient is strictly positive. For each $t<T$, it is strictly decreasing
in $\alpha$ whenever the expected-utility (EU) problem on $[t,T]$ is
well-posed, i.e., $\gamma>\zeta(T)(T-t)/\sigma^2$, where $\zeta(t)$ is
the posterior variance of the drift. The result extends to equality.
Thus, if $\gamma\geq\rho_T$, strict monotonicity holds throughout $[0,T)$.
At a common nonzero posterior mean, ambiguity-averse investors take
smaller positions in absolute value than the EU investor, whereas
ambiguity-seeking investors take larger positions, whenever both
allocations exist and $t<T$.  When the sufficient condition for monotonicity fails,
we show numerically that greater ambiguity aversion may increase risky-asset exposure.

\item[(iv)]
We decompose the equilibrium risky-asset fraction into a myopic component, a learning adjustment, and an ambiguity adjustment. For a fixed nonzero posterior mean and $t<T$, whenever both the equilibrium and the EU benchmark exist, the relative ambiguity adjustment is negative and strictly decreasing in posterior variance under ambiguity aversion, and positive and strictly increasing under ambiguity seeking. For $\alpha\ne\gamma$, the magnitude of the ambiguity adjustment is strictly increasing when $0<\gamma\leq1$ and single-peaked when $\gamma>1$ and $\alpha\geq1$. 
For a fixed positive posterior mean, the equilibrium risky-asset fraction decreases strictly with posterior variance when $\alpha\geq1$, except at $\alpha=\gamma=1$,
where it is constant. For $\alpha<1$, it increases strictly when $\alpha\leq\gamma\leq1$. In the remaining cases with $\alpha<1$, it either increases strictly or exhibits exactly two turning points, a local maximum followed by a local minimum. The same two possibilities arise for the magnitude of the ambiguity adjustment when $\gamma>1$ and $\alpha<1$.
For each fixed $\gamma\ne1$, the nonmonotone pattern occurs for the risky-asset fraction when $\alpha$ is sufficiently close to $1$ from below. For $\gamma>1$, it also occurs for the magnitude of the ambiguity adjustment.

\end{enumerate}

Using parameters estimated from S\&P 500 returns, we illustrate how even a small difference in ambiguity preferences can lead to different responses to drift uncertainty. For $\gamma=3$, the magnitude of the ambiguity adjustment increases strictly with prior drift uncertainty for $\alpha=0.965$, whereas for $\alpha=0.98$, it first increases, then decreases, and then increases again. A separate numerical example shows that greater ambiguity aversion may lead to higher absolute risky-asset exposure and that the direction of this effect may reverse more than once over time. Thus, the monotonicity in ambiguity aversion observed numerically by \citet{guan2024equilibrium} under CARA--CARA preferences need not hold under CRRA--CRRA preferences.

The remainder of the paper is organized as follows.
We conclude this section with a review of the related literature. Section~\ref{sec:pro:formulation} introduces the model and defines equilibrium. Section~\ref{sec:policy_evaluation} evaluates affine strategies and their spike variations and characterizes the admissibility of affine strategies.
Section~\ref{sec:verification} derives the equilibrium ODE
system and establishes a necessary and sufficient condition for the existence of a unique equilibrium within the affine class.
Section~\ref{sec:comparative_statics} examines how ambiguity preferences and posterior variance affect portfolio choice.
Section~\ref{sec:ne} presents numerical examples.

\subsection{Related Literature}
Our work is related to the literature on time-inconsistent
stochastic control. Two common approaches to time inconsistency
are pre-commitment optimization (see, e.g.,
\citet{zhou2000continuous}, \citet{cong2016pre}, and
\citet{christensen2022moment}) and equilibrium control
(see, e.g., \citet{bjork2017time}, \citet{wang2025stochastic},
\citet{hu2012time}, \citet{hu2017time}, and
\citet{yan2019open}). {Under the pre-commitment approach,} the decision
maker commits to a strategy that is optimal from the perspective
of her initial self. {Under the equilibrium approach,} the problem is formulated
as an intrapersonal game among the decision maker's successive
selves. We adopt the latter approach to study portfolio
selection under smooth ambiguity preferences.

Several studies examine dynamic portfolio selection under
smooth ambiguity preferences. In a continuous-time market with
a Gaussian prior on the unknown drift and two power utility
functions, \citet{balter2021time} compare the pre-commitment
and dynamically consistent strategies. In their extension
incorporating Bayesian learning, the investor can revise her
portfolio strategy only once at an intermediate date.
\citet{guan2022continuous} study the continuous-time
pre-commitment problem in incomplete markets and develop a
solution method based on an efficient frontier and a distorted
duality approach. \citet{bauerle2024optimal} incorporate
Bayesian learning into the portfolio selection problem under
smooth ambiguity preferences and characterize the optimal
strategy through an auxiliary expected-utility maximization
problem with a modified prior distribution. In contrast,
both \citet{guan2024equilibrium} and the present paper study
continuous-time equilibrium portfolio selection with Bayesian
learning, allowing the investor to revise her portfolio
strategy continuously as new information becomes available.

Our paper is also related to the literature on the comparative
statics of ambiguity aversion. In a static portfolio selection
model, \citet{Gollier11} shows that greater ambiguity aversion
does not necessarily reduce the demand for the uncertain asset
and derives several sufficient conditions for such a reduction.
In particular, under his assumptions, it suffices that the
model-specific return distributions can be ranked according
to the monotone likelihood ratio order. Although this ordering
also holds in our Gaussian setting, our numerical example in
Section~\ref{sec:ne} shows that the same monotonicity need not
hold in a continuous-time equilibrium with Bayesian learning.
Theorem~\ref{prop:decrease} relates this monotonicity to the
well-posedness of the corresponding expected-utility problem
over the remaining investment horizon.

The effect of ambiguity aversion on portfolio choice may also
depend on how absolute ambiguity aversion varies with the
underlying utility level. Decreasing absolute ambiguity
aversion has been studied theoretically by
\citet{CherbonnierGollier2015} and is supported by the
experimental evidence of \citet{BaillonPlacido2019} and
\citet{BergerBosetti2020}. Under ambiguity aversion, the
CARA--CARA specification in \citet{guan2024equilibrium}
implies that the Arrow--Pratt measure of absolute ambiguity
aversion associated with $V\circ U^{-1}$ is increasing in
the inner utility level. Under the CRRA--CRRA specification
considered in this paper, this measure is decreasing,
constant, or increasing according to whether $\gamma<1$,
$\gamma=1$, or $\gamma>1$, respectively.

\section{Problem Setup}\label{sec:pro:formulation}

\subsection{Financial Market}

Let \(T > 0\) be a finite investment horizon. Consider a complete filtered probability space \((\Omega,\mathcal F,\mathbb F,\mathbb P)\), where \(\mathbb F=\{\mathcal F_t\}_{t\in[0,T]}\) satisfies the usual conditions and represents the full market information.

The financial market consists of a risk-free asset and a risky asset. For simplicity, we assume a zero risk-free interest rate. The stock price process \(S = \{S_t\}_{t \in [0, T]}\) evolves according to the stochastic differential equation (SDE)
\[
\mathrm{d}S_t = S_t(Z \, \mathrm{d}t + \sigma \, \mathrm{d}W_t),\quad S_0=1,
\]
where \(W = \{W_t\}_{t \in [0, T]}\) is a standard Brownian motion with respect to the filtration \(\{\mathcal{F}_t\}_{t \in [0, T]}\), \(\sigma>0\) is the constant volatility, and \(Z\) is an unknown constant drift.

We assume that \(Z\) has a Gaussian prior distribution:
\[
Z \sim N(\beta_0, \sigma_0^2),
\]
where \(\beta_0 \in \mathbb{R}\) and \(\sigma_0>0\) are known constants. The random drift $Z$ is assumed to be $\mathcal F_0$-measurable and independent of $W$. The investor observes only the stock price process and hence cannot observe $Z$ directly. Her information is represented by the natural filtration \(\{\mathcal{F}_t^S\}\) generated by $S$.  
Let $Y=\{Y_t\}_{t\in[0,T]}$ denote the log-price process, defined by
$$
Y_t \triangleq \log S_t, \quad t \in[0, T].
$$
Define the posterior mean process $\bbeta=\{\bbeta_t\}_{t\in[0,T]}$ by
\[
\bbeta_t \triangleq \mathbb{E}[Z \mid \mathcal{F}_t^S], \quad t \in [0, T].
\]
Then
$$\bbeta_t = \zeta(t) \left( \frac{Y_t - Y_0}{\sigma^2} + \frac{t}{2} + \frac{\beta_0}{\sigma_0^2} \right),\quad t\in[0,T],$$ where the deterministic posterior variance is given by
$$\zeta(t)\triangleq \frac{\sigma^2 \sigma_0^2}{\sigma^2 + t \sigma_0^2},\quad t\in[0,T].$$
The posterior distribution of \(Z\) given \(\mathcal{F}_t^S\) is also Gaussian:
\begin{equation}\label{equ:posterior}
Z \mid \mathcal{F}_t^S \sim N(\bbeta_t, \zeta(t)).
\end{equation}

Define the innovation process $W^S=\{W_t^S\}_{t\in[0,T]}$ by
\begin{equation*}
	W^S_t\trieq\int_0^t{ \frac{Z-\bbeta_s}{\sigma}}\mathrm{d}s+ W_t.
\end{equation*}
By the innovation theorem, $W^S$ is a Brownian motion with respect to the filtration $\{\mathcal F_t^S\}$ under $\mathbb P$; see, for example, \citet[Proposition 2]{Bis2019}. Under the observation filtration $\{\mathcal F_t^S\}$, the stock price dynamics become
\begin{equation*}
	\rd S_t=S_t(\bbeta_t\rd t+\sigma\rd W^S_t).
\end{equation*}
The posterior mean process satisfies
\[
\mathrm{d} \bbeta_t = \frac{\zeta(t)}{\sigma} \, \mathrm{d}W^S_t = \frac{\zeta(t)}{\sigma^2} \left[(Z - \bbeta_t) \, \mathrm{d}t + \sigma \, \mathrm{d}W_t \right].
\]

\subsection{Smooth Ambiguity Preferences and Equilibrium Strategies} 

The investor can trade continuously over $[0,T]$. A \emph{trading strategy} is an \(\{\mathcal{F}_t^S\}\)-progressively measurable process $\pi=\{\pi_t\}_{t\in[0,T]}$ satisfying
\begin{equation*}
\int_0^T \pi_t^2\mathrm{d}t<\infty\text{ a.s.}
\end{equation*}
For every $t\in[0,T]$, ${\pi}_t$ is the proportion of wealth invested in the stock at time $t$. 
Given a trading strategy $\pi$, the associated self-financing wealth process $X=\{X_t\}_{t\in[0,T]}$ satisfies
\begin{equation}\label{equ:x}
	\mathrm{d}X_t=\pi_tX_t\bbeta_t\mathrm{d}t
	+\pi_t X_t\sigma\mathrm{d}W^S_t. 
\end{equation}

For $t\in[0,T]$ and $x>0$, let $X^{t,x;\pi}$ denote the solution of \eqref{equ:x} on $[t,T]$ with $X_t^{t,x;\pi}=x$.

Following \citet{Klibanoff05}, the investor evaluates $\pi$ by
\begin{equation}\label{eq:sm:t:J}
J(t,x;\pi)
\triangleq
\mathbf E\left[
    V\circ U^{-1}\left(
        \mathbf E\left[
            U(X_T^{t,x;\pi})\mid Z,\mathcal F_t^S
        \right]
    \right)
    \,\middle|\,\mathcal F_t^S
\right],\quad x>0,
\end{equation}
where
\begin{hitemize}
	\item $U$ is an increasing concave function capturing risk aversion;
	\item $V$ is an increasing function, with the curvature of $V\circ U^{-1}$ determining her ambiguity attitude. Following \citet{Klibanoff05}, the investor is ambiguity averse, ambiguity neutral, or ambiguity seeking if $V\circ U^{-1}$ is concave, linear, or convex, respectively.
\end{hitemize}

We specify the inner utility function $U$ and the outer utility function $V$ in CRRA form:
$$U(x)=
\begin{cases}
	\frac{x^{1-\gamma}}{ 1-\gamma} & \text{if }\gamma>0 \text{ and } \gamma \ne 1,\\
	 \log x &\text{if }\gamma=1,
\end{cases}
\text{ and }V(x)=
\begin{cases}
	\frac{x^{1-\alpha}} {1-\alpha} & \text{if } \alpha \ne 1,\\
	 \log x &\text{if }\alpha=1.
\end{cases}
$$
The investor is ambiguity averse if $\alpha>\gamma$,
ambiguity neutral if $\alpha=\gamma$, and ambiguity seeking if
$\alpha<\gamma$.  For $\alpha>\gamma$, absolute ambiguity aversion is decreasing 
if $\gamma<1$, constant if $\gamma=1$, and increasing if $\gamma>1$. 
The case $0<\gamma<1$ with $\alpha>\gamma$ is consistent with the experimental evidence of decreasing absolute ambiguity aversion reported by \citet{BaillonPlacido2019} and \citet{BergerBosetti2020}.

{
For $t\in[0,T]$, $x>0$, and a trading strategy $\pi$, define the inner expected utility by
\[
g^z(t,x;\pi)\triangleq\mathbf E\left[
U(X_T^{t,x;\pi})\mid Z=z,\mathcal F_t^S
\right], \quad z\in\mathbb R,
\]
where, for each $z\in\mathbb R$, the expectation is taken under the model with drift $z$, holding the observed price history up to time $t$ fixed.
Then the objective function~\eqref{eq:sm:t:J} can be written as
\begin{equation}\label{eq:gzpi:z}
J(t,x;\pi)=\mathbf E\left[
V\circ U^{-1}\left(g^Z(t,x;\pi)\right)
\mid\mathcal F_t^S\right].
\end{equation}

\begin{definition}[Admissibility]\label{def:admissible}
A trading strategy $\pi$ is called \emph{admissible} if, for every
$(t,x)\in[0,T]\times(0,\infty)$ and every $z\in\mathbb R$,
\[
g^z(t,x;\pi)\in\mathbb R
\quad\text{and}\quad
J(t,x;\pi)\in\mathbb R
\quad\text{a.s.}
\]
We denote by $\Pi$ the set of all admissible trading strategies.
\end{definition}
}

We say that \(\pi^* \in \Pi\) is optimal for \((t, x)\) if it maximizes the objective function \eqref{eq:sm:t:J} over \(\Pi\). In the case $V=U$, the objective reduces to the classical conditional expected utility
 \(\mathbf{E}\left[ U(X_T^{t,x;\pi}) \mid \mathcal{F}^S_t \right]\)
 with partial observations. However, when $\alpha\ne\gamma$, the corresponding optimization problem is generally time-inconsistent: {an optimal strategy $\pi^*$ for $(t,x)$ is not necessarily optimal for $(s,X_s^{t,x;\pi^*})$, $t<s<T$.} Following \citet{hu2012time, hu2017time}, we address this time inconsistency by seeking open-loop equilibrium strategies rather than pre-commitment optimal strategies.

Let $L^\infty(\mathcal{F}_t^S)$ denote the space of all essentially
bounded, real-valued, $\mathcal{F}_t^S$-measurable random variables.
 
\begin{definition}\label{def:equilibrium}
An admissible strategy ${{\overbar \pi}}$ is called an \emph{equilibrium strategy} if, for any $(t,x) \in [0,T) \times (0,\infty)$, any $k \in L^\infty(\mathcal{F}_t^S)$, and any sequence $\{\varepsilon_n,n\ge1\}$ with $\varepsilon_n \rightarrow 0^+$, whenever ${\overbar \pi}^{t,\varepsilon_n,k} \in \Pi$ for all sufficiently large $n$, it holds that
	\begin{equation}\label{mv1}
        \limsup_{n\rightarrow\infty}
        \frac{J(t,x; {\overbar \pi}^{t,\varepsilon_n,k})-J(t,x;{\overbar \pi})}{\varepsilon_n}\le 0\quad\text{ a.s.},
	\end{equation}
{where the perturbed strategy $\overbar\pi^{t,\varepsilon_n,k}$ is defined by}
	\begin{equation}\label{equ:barpithk}
		{\overbar \pi}^{t,\varepsilon_n,k}_s=
		\begin{cases}
			{\overbar \pi}_s+k&  \text{if }  s\in [t,t+\varepsilon_n),\\
			{\overbar \pi}_s& \text{otherwise}.
		\end{cases}
	\end{equation}
\end{definition}

We use~\eqref{eq:gzpi:z} in Section~\ref{sec:policy_evaluation} to evaluate a given strategy and in Section~\ref{sec:verification} to characterize equilibrium strategies.

\section{Policy Evaluation}\label{sec:policy_evaluation}

To verify the equilibrium condition~\eqref{mv1}, we derive explicit
expressions for the objective functional under a given strategy and
its spike variations. We consider strategies of the form
\begin{equation}\label{piform}
    \overbar{\pi}_t=a(t)\bbeta_t+b(t),
    \quad t\in[0,T],
\end{equation}
where $a$ and $b$ are bounded, right-continuous deterministic functions from $[0,T]$ to $\mathbb R$. Let $\mathcal D$ denote the class of trading strategies of the form~\eqref{piform}.
  
Let \(\{\mathcal{F}^W_t\}\) be the natural filtration generated by \(W\). Then the \(\sigma\)-algebra generated by \(Z\) and \(\mathcal{F}^S_t\) coincides with that generated by \(Z\) and \(\mathcal{F}^W_t\), i.e.,
\[
\sigma(Z) \vee \mathcal{F}^S_t = \sigma(Z) \vee \mathcal{F}^W_t.
\]
 Given a realization \(z \in \mathbb{R}\), let \(\bbeta^{z}\) be the ``conditional realization'' of \(\bbeta\), which follows the SDE
\begin{equation}\label{equ:y}
\rd \bbeta^{z}_t={\frac{\zeta(t)}{\sigma^2}} \left[(z-\bbeta^{z}_t)\rd t+\sigma \rd W_t\right].
\end{equation}
Throughout this section, fix a candidate strategy $\overbar\pi\in\mathcal D$ of the form \eqref{piform}.
Given a realization \(z \in \mathbb{R}\), the corresponding ``conditional realization'' $\overbar\pi^z$ of $\overbar\pi$  is given by 
$$\overbar\pi^z_t=a(t)\bbeta^z_t+b(t),\quad t\in[0,T].$$ 
Let $\overbar X$ denote the wealth process associated with $\overbar\pi$. 
The corresponding ``conditional realization'' \(\overbar X^{z}\) of \(\overbar X\) satisfies the SDE
\begin{equation}\label{equ:x:mu}
	\mathrm{d}\overbar X^{z}_t=\overbar{\pi}_t^z\overbar X^{z}_tz\mathrm{d}t
	+\overbar{\pi}_t^z\overbar X^{z}_t\sigma\mathrm{d}W_t.
\end{equation}
For every $z\in\mathbb{R}$, \((\overbar X^{z}, \bbeta^{z})\) is a two-dimensional Markov process with respect to the filtration \(\{\mathcal{F}^W_t\}\).  For $f\in C^{1,2,2}([0,T)\times(0,\infty)\times\mathbb R)
\cap C([0,T]\times(0,\infty)\times\mathbb R)$,
the infinitesimal generator
$\mathcal A^{z,\overbar\pi}$ associated with the
state dynamics \eqref{equ:y}--\eqref{equ:x:mu}
is given by
\begin{equation}
	\mathcal{A}^{z,\overbar\pi} f=f_t+(a\beta+b) x zf_x+
	{\frac{\zeta}{\sigma^2}}(z-\beta)f_\beta +\frac{1}{2}\sigma^2 (a\beta+b)^2x^2f_{xx}+\frac{1}{2}{\frac{\zeta^2}{\sigma^2}}f_{\beta\beta}
	+(a\beta+b)x\zeta f_{x\beta}.\label{theclosedform}	
\end{equation}

For given $a$ and $b$, the coefficients in the inner expected utility are determined by the following \emph{policy evaluation ODE system}.
	\begin{equation}\label{equ:ode}
	\begin{cases}
		\sigma^2 \overbar m_1^\prime(t)=2 \zeta(t)\overbar m_1(t)-(1-\gamma)\zeta^2(t)\overbar m_1^2(t)+\gamma\sigma^4a^2(t)
			-2(1-\gamma)\sigma^2\zeta(t)a(t)\overbar m_1(t),
		\\
        \begin{aligned}
            \sigma^2 \overbar m_2^\prime(t)=&-\zeta(t)\overbar m_1(t)-(1-\gamma)\zeta^2(t)\overbar m_1(t)\overbar m_2(t)+\zeta(t)\overbar m_2(t)-\sigma^2a(t)\\ 
            & -	(1-\gamma)\sigma^2\zeta(t)a(t)\overbar m_2(t),
        \end{aligned}
		\\
		\sigma^2 \overbar m_3^\prime(t)=-2\zeta(t)\overbar m_2(t)-(1-\gamma)\zeta^{2}(t)\overbar m_2^2(t),
		\\
		\begin{aligned}\sigma^2 \overbar m_4^\prime(t)=&\zeta(t)\overbar m_4(t) -(1-\gamma)\zeta^2(t)\overbar m_1(t)\overbar m_4(t)+\gamma\sigma^4a(t)b(t)\\&-(1-\gamma)\sigma^2\zeta(t)a(t)\overbar m_4(t)
		-(1-\gamma)\sigma^2\zeta(t)b(t)\overbar m_1(t),
		\end{aligned}
		\\
		\sigma^2 \overbar m_5^\prime(t)=-\zeta(t)\overbar m_4(t)-(1-\gamma)\zeta^2(t)\overbar m_2(t)\overbar m_4(t)-\sigma^2b(t)-(1-\gamma)\sigma^2\zeta(t)b(t)\overbar m_2(t),
		\\
		\sigma^2 \overbar m_6^\prime(t)={\frac{1}{2}}\gamma\sigma^4b^2(t)-\frac{1}{2}(1-\gamma)\zeta^{2}(t) \overbar m_4^2(t)-\frac{1}{2}\zeta^{2}(t) \overbar m_1(t)-(1-\gamma)\sigma^2\zeta(t)\overbar m_4(t)b(t),\\
		\overbar m_1(T)=\overbar m_2(T)=\dots=\overbar m_6(T)=0.
	\end{cases}
\end{equation} 
By solutions of the policy evaluation ODE system, we mean absolutely continuous functions satisfying the equations almost everywhere in time.

The inner expected utility of $\overbar\pi\in\mathcal{D}$ is given by the following lemma.

\begin{lemma}\label{lem:inside_representation}
Fix $\gamma>0$ and $\overbar\pi\in\mathcal D$ of the form \eqref{piform}. The following statements are equivalent.
\begin{enumerate}
    \item[(i)]
    The inner expected utility $g^z(t,x;\overbar\pi)$ is finite for every $z\in\mathbb R$ and $(t,x)\in[0,T]\times(0,\infty)$.

    \item[(ii)]
    The policy evaluation ODE system~\eqref{equ:ode} admits a unique solution on $[0,T]$.

    \item[(iii)]
    The Riccati equation for $\overbar m_1$ in~\eqref{equ:ode} admits a solution on $[0,T]$.
\end{enumerate}
These conditions hold for every $\overbar\pi\in\mathcal D\cap\Pi$. Whenever they hold, the inner expected utility is given by
    \begin{equation}\label{eq:ans:gz}
		g^{z}(t,x;\overbar\pi)=
		\begin{cases}
		{\frac{x^{1-\gamma}}{1-\gamma}}\exp\left\{(1-\gamma)f^{z,\overbar\pi}(t,\bbeta_t)\right\}&\text{ if }\gamma\ne1,\\
		\log x+f^{z,\overbar\pi}(t,\bbeta_t)&\text{ if }\gamma=1,
		\end{cases}
	\end{equation}
	for $(t,x)\in[0,T]\times(0,\infty)$, where $f^{z,\overbar\pi}$ is the quadratic function
	\begin{equation}\label{eq:ans:fz}
		f^{z,\overbar\pi}(t,\beta)=\frac{1}{2} \overbar m_1(t)\beta^2+\overbar m_2(t)\beta z+\frac{1}{2} \overbar m_3(t)z^2+\overbar m_4(t)\beta
		+\overbar m_5(t)z+\overbar m_6(t).
	\end{equation}

\end{lemma}
\proof{\bf Proof.} See Appendix~\ref{app:lem31}.\Halmos

{To evaluate $J(t,x;\overbar\pi)$, we first recall the following
result on Gaussian exponential moments.}
\begin{lemma}\label{lma:exp:normal}
Assume that $\xi\sim N(\overbar \mu,\overbar\sigma^2)$.   
Then, for any $\overbar a, \overbar b\in\mathbb{R}$,
\begin{equation*}
\Ebf[e^{\overbar a\xi^2+\overbar b\xi}]=\begin{cases}\displaystyle
{\frac{1}{\sqrt{1-2\overbar a\overbar\sigma^2}}} e^{{\frac{2\overbar a\overbar\mu^2+2\overbar\mu \overbar b+\overbar b^2\overbar\sigma^2}{2(1-2\overbar a\overbar\sigma^2)}}} &\text{ if}\quad  2\overbar a\overbar\sigma^2<1,\\
\qquad\quad+\infty &\text{ if}\quad  2\overbar a\overbar\sigma^2\ge1.
\end{cases}
\end{equation*}
\end{lemma}
\proof{\bf Proof.} The result follows by completing the square in the Gaussian density.\Halmos
In the next two lemmas, fix $\overbar\pi\in\mathcal D$ and assume that the policy evaluation ODE system~\eqref{equ:ode} admits a solution on the entire interval $[0,T]$. For notational convenience, define
\begin{equation}\label{ell}
\begin{cases}
\ell_i(t)=\zeta(t)^{-1}-(1-\alpha)\overbar m_i(t),\quad i=1,3,\\
\ell_2(t)=\zeta(t)^{-1}+(1-\alpha)\overbar m_2(t),\\
\ell_i(t)=(1-\alpha)\overbar m_i(t),\quad i=4,5,6,
\end{cases}
\end{equation}
where $\overbar m_1,\ldots,\overbar m_6$ are the coefficient functions in \eqref{equ:ode}. The objective functional then admits the following explicit representation. 

\begin{lemma}\label{lemma:jalpha}
Suppose $\gamma>0$ and $\alpha\in\mathbb{R}$.
In the case $\alpha\ne 1$, if $\ell_3(t)>0$, then
    \begin{equation}\label{equ:J}
        \begin{split}
            J(t,x;{\overbar \pi})
            &={\frac{1}{1-\alpha}}{\frac{x^{1-\alpha}}{\sqrt{\zeta(t)\ell_3(t)}}}
            \exp\Biggl\{{\frac{1}{2}}\left[-\ell_1(t)
            +{\frac{\ell_2^2(t)}{\ell_3(t)}}\right]\bbeta_t^2\\
            &\qquad\qquad+\left[\ell_4(t)+{\frac{\ell_5(t)\ell_2(t)}{
           \ell_3(t)}}\right]\bbeta_t
            +{\frac{\ell_5^2(t)}{2\ell_3(t)}}+\ell_6(t)
            \Biggr\};
        \end{split}
    \end{equation}
  if $\ell_3(t)\le0$, then
  \[
  J(t,x; \overbar \pi)=\begin{cases}
  -\infty &\text{ if } \alpha>1,\\
  +\infty &\text{ if } \alpha<1.\\
  \end{cases}
  \]
In the case $\alpha=1$,
    \begin{equation}\label{equ:Jhalpha1*}
        \begin{split}
            J(t,x;{\overbar \pi})
            =\log x +\left[{\frac{1}{2}}\overbar m_1(t)+\overbar m_2(t)+{\frac{1} {2}}\overbar m_3(t)\right]\bbeta_t^2
+\left[\overbar m_4(t)+\overbar m_5(t)\right]\bbeta_t+\frac{1}{2} \overbar m_3(t)\zeta(t)+\overbar m_6(t).
        \end{split}
    \end{equation}
\end{lemma}
\proof{\bf Proof.}
By Lemma~\ref{lem:inside_representation}, for every
$\gamma>0$,
\[
U^{-1}\left(g^z(t,x;\overbar\pi)\right)
=x\exp\left\{f^{z,\overbar\pi}(t,\bbeta_t)\right\}.
\]
It follows that
\[
J(t,x;\overbar\pi)=
\begin{cases}
\displaystyle
\frac{x^{1-\alpha}}{1-\alpha}
\mathbf E\left[
e^{(1-\alpha)f^{Z,\overbar\pi}(t,\bbeta_t)}
\mid\mathcal F_t^S\right],
&\alpha\ne1,\\
\displaystyle
\log x+\mathbf E\left[
f^{Z,\overbar\pi}(t,\bbeta_t)
\mid\mathcal F_t^S\right],
&\alpha=1.
\end{cases}
\]
For $\alpha\ne1$, the result follows from
\eqref{equ:posterior} and Lemma~\ref{lma:exp:normal}.
For $\alpha=1$, taking the conditional expectation
of~\eqref{eq:ans:fz} gives~\eqref{equ:Jhalpha1*}.
\Halmos

Consider the spike variation ${\overbar \pi}^{t,h,k}$ of $\overbar \pi$ defined in \eqref{equ:barpithk}, where $h\in(0,T-t)$ and $k\in L^\infty(\mathcal{F}_t^S)$. Conditional on $\mathcal F_t^S$, the perturbation $k$ is fixed. Since the spike variation changes only the intercept of the affine strategy, the quadratic coefficients $\overbar m_1,\overbar m_2,\overbar m_3$ remain unchanged.
{An argument similar to that in the proof of Lemma~\ref{lemma:jalpha} yields the following representation of $J(t,x;\overbar\pi^{t,h,k})$.}

\begin{lemma}
Suppose $\gamma>0$ and $\alpha\in\mathbb{R}$.
    In the case $\alpha\ne1$, if $\ell_3(t)>0$, then
        \begin{equation}\label{equ:Jh}
        \begin{split}
            J(t,x; {\overbar \pi}^{t,h,k})
            &={\frac{1}{ 1-\alpha}}{\frac{x^{1-\alpha}}{\sqrt{\zeta(t)\ell_3(t)}}}\exp
            \Biggl\{{\frac{1}2}\left[-\ell_1(t)
            +{\frac{\ell^2_2(t)}{\ell_3(t)}}\right]\bbeta_t^2\\
            &\qquad\qquad+\left[ {\overtilde{\ell}}_4(t)+{\frac{\overtilde \ell_5(t)\ell_2(t)}{\ell_3(t)}}\right]\bbeta_t
            +{\frac{{\overtilde \ell}_5^2(t)}{ 2\ell_3(t)}}+ {\overtilde{\ell}}_6(t)
            \Biggr\},
        \end{split}
    \end{equation}
where $\overtilde \ell_i(t)=(1-\alpha)\overtilde m_i(t), i=4,5,6${, and} $(\overtilde m_4,\overtilde m_5,\overtilde m_6)$ is the unique solution to the following ODE system
\begin{equation}\label{equ:odetilde}
	\begin{cases}
		\sigma^2 \overtilde m_4^\prime(s)=\zeta(s)\overtilde m_4(s) -(1-\gamma)\zeta^2(s)\overbar m_1(s)\overtilde m_4(s)+\gamma\sigma^4a(s)b(s) -(1-\gamma)\sigma^2\zeta(s)a(s) \overtilde m_4(s)\\
		\qquad-(1-\gamma)\sigma^2\zeta(s)\overbar m_1(s)b(s)+[\gamma
		\sigma^4a(s)-(1-\gamma)\sigma^2\zeta(s)\overbar m_1(s)]k\mathds{1}_{s\in[t,t+h)},
		\\
		\sigma^2 \overtilde m_5^\prime(s)=-\zeta(s)\overtilde m_4(s)-(1-\gamma)\zeta^2(s)\overbar m_2(s)\overtilde m_4(s)-\sigma^2b(s)-(1-\gamma)\sigma^2\zeta(s)\overbar m_2(s)b(s)\\
		\qquad -[\sigma^2+(1-\gamma)\sigma^2\zeta(s)\overbar m_2(s)]k\mathds{1}_{s\in[t,t+h)},
		\\
		\sigma^2 \overtilde m_6^\prime(s)={\frac{1}{2}}\gamma\sigma^4b^2(s)-\frac{1}{2}(1-\gamma)\zeta^{2}(s)\overtilde m_4^2(s)-\frac{1}{2}\zeta^{2}(s) \overbar m_1(s)-(1-\gamma)\sigma^2\zeta(s)\overtilde m_4(s)b(s)
		\\ \qquad
		+[\gamma\sigma^4b(s)-(1-\gamma)\sigma^2\zeta(s)\overtilde m_4(s)]k\mathds{1}_{s\in[t,t+h)}+
		{\frac{1}{2}}\gamma\sigma^4k^2\mathds{1}_{s\in[t,t+h)}
		,\\
		\overtilde m_4(T)=\overtilde m_5(T)=\overtilde m_6(T)=0.
	\end{cases}
\end{equation}
In particular, $\overtilde m_i(s)=\overbar m_i(s)$ for $s\in[t+h,T]$ and $i=4,5,6$. If $\ell_3(t)\le0$, then
  \[
  J(t,x; {\overbar \pi}^{t,h,k})=\begin{cases}
  -\infty &\text{ if } \alpha>1,\\
  +\infty &\text{ if } \alpha<1.\\
  \end{cases}
  \]
In the case $\alpha=1$,  
    \begin{equation}\label{equ:Jhalpha1}
        \begin{split}
            J(t,x; {\overbar \pi}^{t,h,k})
            =\log x+\left[{\frac{1}{2}}\overbar m_1(t)+\overbar m_2(t)+{\frac{1}{2}}\overbar m_3(t)\right]\bbeta_t^2
+\left[\overtilde m_4(t)+\overtilde m_5(t)\right]\bbeta_t+\frac{1}{2} \overbar m_3(t)\zeta(t)+\overtilde m_6(t).
        \end{split}
    \end{equation}
\end{lemma}
\proof{\bf Proof.}
The proof is similar to that of Lemma~\ref{lemma:jalpha} and is omitted.
\Halmos

\begin{corollary}\label{cor:m3}
Let $\overbar\pi\in\mathcal D$. Then $\overbar\pi$ is
admissible if and only if the policy evaluation ODE
system~\eqref{equ:ode} admits a solution on $[0,T]$ satisfying
\[
\ell_3(t)=\zeta(t)^{-1}-(1-\alpha)\overbar m_3(t)>0,
\quad t\in[0,T].
\]
\end{corollary}
\proof{\bf Proof.}
By Lemma~\ref{lem:inside_representation}, the inner expected
utility is finite for every $z\in\mathbb R$ and
$(t,x)\in[0,T]\times(0,\infty)$ if and only if
the policy evaluation ODE system~\eqref{equ:ode} admits
a solution on $[0,T]$. Given such a solution,
Lemma~\ref{lemma:jalpha} implies that $J(t,x;\overbar\pi)$
is finite almost surely if and only if $\ell_3(t)>0$.
For $\alpha=1$, this condition holds automatically since
$\ell_3(t)=\zeta(t)^{-1}>0$. The result follows from
Definition~\ref{def:admissible}.
\Halmos

\section{Characterization of Equilibrium Strategies}
\label{sec:verification}
We now characterize equilibria within the class $\mathcal D$. {We first derive the equilibrium ODE system and then establish necessary and sufficient conditions for its solvability.} 

\subsection{The Equilibrium ODE System}

In the policy evaluation ODE system~\eqref{equ:ode}, the functions $a$ and $b$ are given. Imposing the equilibrium condition~\eqref{mv1} determines these functions and leaves
a closed system for the three quadratic coefficients. To state the result, let
\begin{equation*}
A(t,x_1,x_2)=\frac{\zeta(t)^{-1}+(1-\alpha) x_1}{{\zeta(t)^{-1}-(1-\alpha) x_2}}.
\end{equation*}
We refer to the following system as the \emph{equilibrium ODE system}.
\begin{equation}\label{equ:ode2}
	\begin{cases}
		\sigma^2 m_1^\prime(t)=2 \zeta(t)m_1(t)-{\frac{1-\gamma}{ \gamma}}\zeta^2(t)m_1^2(t)+{\frac{1}{\gamma}}[1+(1-\gamma)\zeta(t)m_2(t)]^2 A^2(t,m_2(t),m_3(t)),
		\\
		\begin{aligned}
        \sigma^2 m_2^\prime(t)=&-{\frac{1}{\gamma}}\zeta(t)m_1(t)-{\frac{1-\gamma}{ \gamma}}\zeta^2(t)m_1(t)m_2(t)+\zeta(t)m_2(t)\\
		&\quad -{\frac{1}{\gamma}}[1+(1-\gamma)\zeta(t)m_2(t)]^2 A(t,m_2(t),m_3(t)),
        \end{aligned}
		\\
		\sigma^2 m_3^\prime(t)=-2\zeta(t)m_2(t)-(1-\gamma)\zeta^{2}(t)m_2^2(t),
		\\
		m_1(T)=m_2(T)=m_3(T)=0.
	\end{cases}
\end{equation}
The following theorem characterizes equilibrium strategies in $\mathcal D$.
\begin{theorem}\label{thm:gammane1}
Suppose $\gamma>0$ and $\alpha\in\mathbb{R}$. Let $\overbar \pi \in \mathcal{D}\cap\Pi$ be given by \eqref{piform}. Then $\overbar\pi$ is an equilibrium if and only if $b(t)=0$ for all $t\in[0,T)$ and
\begin{equation}\label{equ:aaa}
a(t)=\frac{(1-\gamma)\zeta(t)m_1(t)}{\gamma\sigma^2}
+\frac{[1+(1-\gamma)\zeta(t)m_2(t)]
[\zeta(t)^{-1}+(1-\alpha)m_2(t)]
}{\gamma\sigma^2[\zeta(t)^{-1}-(1-\alpha)m_3(t)]},
\quad t\in[0,T),
\end{equation}
where $(m_1,m_2,m_3)$ is a solution to the {equilibrium ODE system} \eqref{equ:ode2}.
Since the values of $a$ and $b$ at $T$ do not affect terminal wealth, we adopt the continuous extensions $a(T)=1/(\gamma\sigma^2)$ and $b(T)=0$.
\end{theorem}
\proof{\bf Proof.}
See Appendix \ref{app:maintheorem}.
\Halmos

For any solution $(m_1,m_2,m_3)$ of~\eqref{equ:ode2} on $[0,T]$, let $a$ be given by~\eqref{equ:aaa} and $b\equiv0$. Direct substitution shows that the unique solution of the policy evaluation ODE system~\eqref{equ:ode} is given by
\begin{equation}\label{eq:evaluation_at_equilibrium}
\begin{aligned}
\overbar m_i(t)=m_i(t),\ i=1,2,3,\quad \overbar m_4(t)=\overbar m_5(t)=0,\quad \overbar m_6(t)=\frac{1}{2\sigma^2}\int_t^T\zeta(s)^2m_1(s)\,\rd s.
\end{aligned}
\end{equation}
Thus, for the candidate equilibrium strategy, we use
$m_i$ in place of $\overbar m_i$ in~\eqref{ell}
for $i=1,2,3$.

\subsection{Solvability of the Equilibrium ODE System}
\label{sec:ode_solvability}

{We derive necessary and sufficient conditions for the solvability of the equilibrium ODE system}~\eqref{equ:ode2} on \([0,T]\). Since \(1-(1-\alpha)\zeta(t)m_3(t)\) is continuous, equals one at \(T\), and cannot vanish along a solution of~\eqref{equ:ode2}, any solution on \([0,T]\) must satisfy
\begin{equation}\label{eq:ode_positive_denominator}
1-(1-\alpha)\zeta(t)m_3(t)>0,\quad t\in[0,T].
\end{equation}
The right-hand side of~\eqref{equ:ode2} is smooth in the region defined by this condition. Since the terminal condition lies in the interior of this region, the standard local existence and uniqueness theorem for ODEs yields a unique local solution backward from $T$. By the continuation theorem for ODEs, the solution can be extended to $[0,T]$ provided that the coefficient vector remains bounded and the denominator remains bounded away from zero. 

Define the normalized investment horizon $\rho_T$ by
\begin{equation}\label{eq:normalized_horizon}
\rho_T\triangleq\frac{\zeta(T)T}{\sigma^2}=\frac{\sigma_0^2T}{\sigma^2+\sigma_0^2T}\in(0,1).
\end{equation}

We first transform~\eqref{equ:ode2} into an autonomous system. Recall that $\zeta(t)=\sigma^2\sigma_0^2/(\sigma^2+t\sigma_0^2)$ satisfies $\zeta'(t)=-\zeta(t)^2/\sigma^2$.  Introduce the normalized time-to-maturity variable $s$ and rescale the coefficients as follows:
\begin{equation}\label{eq:scalar_normalization}
\resizebox{\linewidth}{!}{$
s=\frac{\zeta(T)}{\sigma^2}(T-t),\quad
n_1(s)=-\frac{\zeta(t)^2m_1(t)}{\zeta(T)},\quad
n_2(s)=\zeta(t)m_2(t),\quad
n_3(s)=\zeta(T)\left[\zeta(t)^{-1}-(1-\alpha)m_3(t)\right].
$}
\end{equation}

As $t$ decreases from $T$ to $0$, $s$ increases from $0$
to $\rho_T$. Since $\zeta(T)/\zeta(t)=1-s$, we have
\[
n_3(s)=(1-s)\left[1-(1-\alpha)\zeta(t)m_3(t)\right].
\]
Hence, condition~\eqref{eq:ode_positive_denominator} is equivalent to $n_3(s)>0$ for all $s\in[0,\rho_T]$.

For notational convenience, define
\[
C_\gamma(s)=1+(1-\gamma)n_2(s),\quad
C_\alpha(s)=1+(1-\alpha)n_2(s).
\]
Then $A(t,m_2(t),m_3(t))=(1-s)C_\alpha(s)/n_3(s)$.
Under the transformation~\eqref{eq:scalar_normalization},
the equilibrium ODE system~\eqref{equ:ode2} becomes the
following autonomous initial-value problem
\begin{equation}\label{eq:scalar_normalized_system}
\begin{cases}
\displaystyle
n_1'(s)=-\frac{1-\gamma}{\gamma}n_1(s)^2
+\frac{C_\gamma(s)^2C_\alpha(s)^2}{\gamma n_3(s)^2},\\
\displaystyle
n_2'(s)=\frac{C_\gamma(s)}{\gamma n_3(s)}
\left[C_\gamma(s)C_\alpha(s)-n_1(s)n_3(s)\right],\\
\displaystyle
n_3'(s)=-1-(1-\alpha)n_2(s)\left[1+C_\gamma(s)\right],\\
n_1(0)=n_2(0)=0,\quad n_3(0)=1.
\end{cases}
\end{equation}
{The normalized system~\eqref{eq:scalar_normalized_system} depends only on the two preference parameters $\gamma$ and $\alpha$.} By continuity and the initial conditions $C_\gamma(0)=n_3(0)=1$, there exists $\varepsilon>0$ such that both functions are
strictly positive on $[0,\varepsilon)$.

Although~\eqref{eq:scalar_normalized_system} is three-dimensional, it admits an invariant after a time change. Introduce an auxiliary time variable $\tau$ locally by
\[
\frac{\rd\tau(s)}{\rd s}=\frac{C_\gamma(s)}{\gamma n_3(s)},\quad \tau(0)=0.
\]
Direct differentiation (see Appendix~\ref{app:lem}) yields the identity
\begin{equation}\label{eq:n1n3}
n_1(s)n_3(s)=\left[1+n_2(s)\right]C_\alpha(s)-C_\gamma(s)e^{-(\alpha-\gamma)\tau(s)}.
\end{equation}
Let $s=s(\tau)$ denote the local inverse of the strictly increasing function $\tau=\tau(s)$, and set $n(\tau)=n_2(s(\tau))$. By the chain rule, $n'(\tau)=n_2'(s(\tau))/\tau'(s(\tau))$. Substituting~\eqref{eq:n1n3} into the second equation of~\eqref{eq:scalar_normalized_system} gives a scalar Riccati equation for $n$.
Thus, for fixed $\gamma>0$ and $\alpha\in\mathbb R$, we consider the following initial-value problem.
\begin{equation}\label{eq:scalar_reduction}
\begin{cases}
\displaystyle
n'(\tau)=\left[1+(1-\gamma)n(\tau)\right]e^{-(\alpha-\gamma)\tau}
-\gamma n(\tau)\left[1+(1-\alpha)n(\tau)\right],\quad \tau\geq0,\\
n(0)=0.
\end{cases}
\end{equation}
For simplicity, we retain the notation $C_\gamma$ and $C_\alpha$ in the new time variable $\tau$, so that
\begin{equation}\label{eq:scalar_auxiliary}
C_\gamma(\tau)=1+(1-\gamma)n(\tau),\quad
C_\alpha(\tau)=1+(1-\alpha)n(\tau).
\end{equation}
The next lemma establishes the global existence and uniqueness of the solution to~\eqref{eq:scalar_reduction} and shows how to recover the solution to the equilibrium ODE system~\eqref{equ:ode2}.

\begin{lemma}\label{lem:scalar_reduction}
The scalar equation~\eqref{eq:scalar_reduction} and the associated time change have the following properties.
\begin{itemize}
\item[(i)]
\eqref{eq:scalar_reduction} admits a unique solution $n\in C^1([0,\infty))$. Moreover,
\[
\begin{aligned}
&n(\tau)>0,\quad \tau>0,\\
&C_\gamma(\tau)>0,\ C_\alpha(\tau)>0,\quad \tau\ge0.
\end{aligned}
\]

\item[(ii)]
{Let} $\widehat n_3(\tau)=n_3(s(\tau))$ wherever the local time change is defined. The functions $\widehat n_3$ and $s$ extend to $[0,\infty)$ and admit the following representations in terms of $n$.
\begin{align}
\widehat n_3(\tau)
&=\exp\left\{-\gamma\int_0^\tau
\left[\frac{C_\alpha(u)}{C_\gamma(u)}
+(1-\alpha)n(u)\right]\rd u \right\},
\label{eq:n3}\\
s(\tau)
&=\gamma\int_0^\tau
\frac{\widehat n_3(u)}{C_\gamma(u)}\rd u,
\quad
s_\infty=\lim_{\tau\to\infty}s(\tau)\in(0,\infty].
\label{eq:stau}
\end{align}
In particular, $\widehat n_3(\tau)>0$ and
\[
s'(\tau)=\frac{\gamma \widehat n_3(\tau)}{C_\gamma(\tau)}>0,
\quad \tau\ge0.
\]
Consequently, $s$ maps $[0,\infty)$ bijectively onto $[0,s_\infty)$ and has a continuously differentiable inverse,  denoted by $\tau(s)$.

\item[(iii)]
    For any $t\in[0,T]$ such that ${\zeta(T)(T-t)}/{\sigma^2}<s_\infty$, define
    \[
    \tau_t=\tau\left(\frac{\zeta(T)(T-t)}{\sigma^2}\right).
    \]
The equilibrium ODE system~\eqref{equ:ode2} admits a unique
    solution on $[t,T]$, whose value at time $t$ is given by
    \begin{equation}\label{eq:scalar_reconstruction}
    \begin{aligned}
    m_1(t)&=-\frac{\zeta(T)}{\zeta(t)^2\widehat n_3(\tau_t)}
    \left\{[1+n(\tau_t)]C_\alpha(\tau_t)
    -C_\gamma(\tau_t)e^{-(\alpha-\gamma)\tau_t}
    \right\},\\
    m_2(t)&=\frac{n(\tau_t)}{\zeta(t)},\\
    m_3(t)&=\frac{\gamma}{\zeta(T)}
    \int_0^{\tau_t}
    \frac{n(u)[1+C_\gamma(u)]\widehat n_3(u)}
    {C_\gamma(u)}\rd u.
    \end{aligned}
    \end{equation}
    In addition, 
    \begin{equation}\label{eq:scalar_denominator}
    1-(1-\alpha)\zeta(t)m_3(t)
    =\frac{\widehat n_3(\tau_t)}{1-s(\tau_t)}>0.
    \end{equation}
    The strict inequality follows from $\widehat n_3(\tau_t)>0$ and $s(\tau_t)\le\rho_T<1$. Consequently, the {equilibrium ODE system}~\eqref{equ:ode2} admits a unique solution on $[0,T]$ satisfying~\eqref{eq:ode_positive_denominator} if and only if $\rho_T<s_\infty$.
\end{itemize}
\end{lemma}
\proof{\bf Proof.} See Appendix~\ref{app:lem}.\Halmos

{Here, $s_\infty$ depends only on the preference parameters $\gamma$ and $\alpha$, whereas the market parameters and the investment horizon enter the solvability condition only through $\rho_T$.}
It remains to characterize the range of the time-change function in terms of $\alpha$ and $\gamma$. 

We first consider the case $\alpha\geq1$, for which the {equilibrium ODE system} is solvable on any finite investment horizon.

\begin{proposition}\label{prop:alphageq1}
For every $\gamma>0$, $\alpha\geq1$, and $T>0$, the {equilibrium ODE system}~\eqref{equ:ode2} admits a unique solution $(m_1,m_2,m_3)\in C^1([0,T];\mathbb R^3)$ satisfying~\eqref{eq:ode_positive_denominator}.
\end{proposition}
\proof{\bf Proof.} See Appendix~\ref{app:alphageq1}.\Halmos

For $\gamma>0$ and $\alpha<1$, define the upper endpoint of the range of the time-change function by
\begin{equation}\label{eq:L}
L(\alpha,\gamma)\triangleq s_\infty
=\gamma\int_0^\infty\frac{\widehat n_3(\tau)}{C_\gamma(\tau)}\,\rd\tau.
\end{equation}
 The following lemma establishes the continuity, monotonicity, and limiting properties of $L$.

\begin{lemma}\label{lem:L}
The function $L:(-\infty,1)\times(0,\infty)\to(0,1)$ has the following properties.
\begin{enumerate}
\item[(i)] $L(\alpha,\gamma)\in(0,1)$, and $L$ is jointly continuous and strictly increasing in each argument  on
$(-\infty,1)\times(0,\infty)$.

\item[(ii)] In the expected-utility (EU) case $(\alpha=\gamma)$,
\begin{equation}\label{eq:lemL}
L(\gamma,\gamma)=\gamma,\quad 0<\gamma<1.
\end{equation}
For every fixed $\gamma>0$,
\[
\lim_{\alpha\to-\infty}L(\alpha,\gamma)=0\quad \text{and}
\quad
\lim_{\alpha\uparrow1}L(\alpha,\gamma)=1.
\]

\item[(iii)] For every fixed $\alpha<1$,
\[
\lim_{\gamma\downarrow0}L(\alpha,\gamma)
=\begin{cases}
0,&\alpha\le0,\\
\displaystyle\frac{1}{\alpha+(1-\alpha)e^{1/\alpha}},&0<\alpha<1,
\end{cases}
\quad
\lim_{\gamma\to\infty}L(\alpha,\gamma)=1.
\]

\item[(iv)] For $\gamma>1$,
\[
L(\alpha,\gamma)>\frac{\gamma-1}{\gamma-\alpha}.
\]
\end{enumerate}
\end{lemma}
\proof{\bf Proof.} See Appendix~\ref{app:lemL}.\Halmos

{For $\alpha<1$, Lemma~\ref{lem:scalar_reduction} implies that the
equilibrium ODE system~\eqref{equ:ode2} admits a unique solution
on $[0,T]$ if and only if $L(\alpha,\gamma)>\rho_T$.} The following proposition characterizes the solvability threshold $\alpha_T$ as a function of the risk aversion parameter $\gamma$.

\begin{proposition}\label{prop:alpha<1}
For a fixed normalized investment horizon $\rho_T$, there exists a unique $\alpha_0=\alpha_0(\rho_T)\in(\rho_T,1)$ satisfying 
\begin{equation}\label{eq:alpha0}
\frac{1}{\alpha_0+(1-\alpha_0)e^{1/\alpha_0}}
=\rho_T.
\end{equation}
Furthermore, there exists a unique function $\alpha_T:(0,\infty)\to(-\infty,\alpha_0)$ satisfying
\[
L(\alpha_T(\gamma),\gamma)=\rho_T,
\quad \gamma>0.
\]
This function is continuous and strictly decreasing, with
\[
\lim_{\gamma\downarrow0}\alpha_T(\gamma)=\alpha_0,\quad
\lim_{\gamma\to\infty}\alpha_T(\gamma)=-\infty.
\]
For every $\gamma>0$ and $\alpha<1$, {the equilibrium ODE system}~\eqref{equ:ode2} admits a unique solution
$(m_1,m_2,m_3)\in C^1([0,T];\mathbb R^3)$
satisfying~\eqref{eq:ode_positive_denominator}
if and only if
\[
\alpha>\alpha_T(\gamma).
\]
\end{proposition}
\proof{\bf Proof.} See Appendix~\ref{app:alpha<1}.\Halmos

For each \(\gamma>0\), \(\alpha_T(\gamma)\) is the unique root of
\(L(\alpha,\gamma)=\rho_T\) in \((-\infty,1)\). Since
\(\alpha_T(\gamma)<1\), the condition \(\alpha>\alpha_T(\gamma)\) is
automatically satisfied when \(\alpha\ge1\). Combining
Propositions~\ref{prop:alphageq1} and~\ref{prop:alpha<1} yields the
following unified criterion.

\begin{corollary}\label{cor:unified_solvability}
For every $\gamma>0$ and $\alpha\in\mathbb R$, the {equilibrium ODE system}~\eqref{equ:ode2} admits a unique solution on $[0,T]$ satisfying~\eqref{eq:ode_positive_denominator} if and only if $\alpha>\alpha_T(\gamma)$.
\end{corollary}

\begin{remark}\label{rmk:scope_reduction}
In our problem, the time change and the invariant~\eqref{eq:n1n3}
allow us to eliminate the product $n_1n_3$ from the equation for $n_2$, leading to the scalar Riccati equation~\eqref{eq:scalar_reduction}. The same approach may be applied to other singular and highly nonlinear ODE systems whenever a suitable time change and an invariant permit a similar reduction. If the remaining components can be recovered
uniquely by integration and substitution, one can study existence and uniqueness by examining the scalar equation and the range of the inverse time change.
\end{remark}

The EU case $\alpha=\gamma$ follows as a special case.

\begin{proposition}\label{prop:expected_utility}
For $\alpha=\gamma>0$, {the equilibrium ODE system}~\eqref{equ:ode2}
admits a unique solution
$(m_1,m_2,m_3)\in C^1([0,T];\mathbb R^3)$ satisfying
\eqref{eq:ode_positive_denominator} if and only if $\gamma>\rho_T$. When $\gamma>\rho_T$, the candidate equilibrium coefficient in~\eqref{equ:aaa} takes the explicit form
\begin{equation}\label{eq:expected_utility_coefficient}
a(t)=\frac{\zeta(t)^{-1}}
{\gamma\sigma^2\zeta(T)^{-1}-(T-t)},
\quad t\in[0,T],
\end{equation}
which coincides with the EU benchmark in \citet[Proposition~23 and Remark~8]{Bis2019}.
\end{proposition}
\proof{\bf Proof.} See Appendix~\ref{app:expected_utility}.\Halmos

{
\begin{theorem}\label{prop:scalar_admissibility}
Fix $\gamma>0$ and $\alpha\in\mathbb R$. An equilibrium
strategy exists in $\mathcal D$ if and only if
\[
    \alpha>\alpha_T(\gamma).
\]
Under the terminal convention in Theorem~\ref{thm:gammane1},
the equilibrium strategy, whenever it exists, is unique in
$\mathcal D$ and takes the form
\[
    \overbar\pi_t=a(t)\bbeta_t,
    \quad t\in[0,T),
\]
where $a$ is given by~\eqref{equ:aaa}.
\end{theorem}
\proof{\bf Proof.}
Necessity follows from Theorem~\ref{thm:gammane1} and
Corollary~\ref{cor:unified_solvability}. For sufficiency, suppose that $\alpha>\alpha_T(\gamma)$.
By Corollary~\ref{cor:unified_solvability}, the equilibrium
ODE system~\eqref{equ:ode2} admits a unique solution on
$[0,T]$ satisfying~\eqref{eq:ode_positive_denominator}.
Let $a$ be given by~\eqref{equ:aaa} and set $b\equiv0$.
It follows from~\eqref{eq:evaluation_at_equilibrium} that
the corresponding policy evaluation ODE system~\eqref{equ:ode}
admits a solution on $[0,T]$ with
\[
\ell_3(t)=\zeta(t)^{-1}-(1-\alpha)m_3(t)>0,
\quad t\in[0,T].
\]
Hence, $\overbar\pi$ is admissible by Corollary~\ref{cor:m3}
and is an equilibrium strategy by Theorem~\ref{thm:gammane1}.
Uniqueness follows from Theorem~\ref{thm:gammane1} and the
uniqueness of the solution to~\eqref{equ:ode2}.
\Halmos
}

{
Proposition~\ref{prop:alpha<1} and Theorem~\ref{prop:scalar_admissibility}
show that the threshold $\alpha_T(\gamma)$ for equilibrium existence
decreases strictly with risk aversion. For $0<\gamma\leq\rho_T$,
the classical expected-utility maximization problem is
ill-posed \citep{LongoMainini2018,Bis2019}. Under smooth
ambiguity preferences, however, sufficiently strong ambiguity
aversion restores the existence of a unique affine equilibrium.
Specifically, when $0<\gamma<\rho_T$, we have
$\alpha_T(\gamma)>\gamma$, so ambiguity aversion alone is
insufficient to guarantee equilibrium existence. At
$\gamma=\rho_T$, an affine equilibrium exists if and only if the
investor is ambiguity averse $(\alpha>\gamma)$. When
$\gamma>\rho_T$, we have $\alpha_T(\gamma)<\gamma$, and
an equilibrium exists even for ambiguity-seeking investors
with $\alpha_T(\gamma)<\alpha<\gamma$.
}

We next establish basic properties of the equilibrium portfolio coefficient.

\begin{proposition}\label{prop:portfolio_bounds}
Fix $\gamma>0$ and suppose that $\alpha>\alpha_T(\gamma)$. Then $a$ is continuous and strictly positive on $[0,T]$. If $0<\gamma<1$ and $\alpha\ge1$, then
\begin{equation}\label{eq:portfolio_myopic_bound}
0<a(t)<\frac{1}{\gamma\sigma^2},
\quad t\in[0,T).
\end{equation}
\end{proposition}
\proof{\bf Proof.}
See Appendix~\ref{app:portfolio_bounds}.
\Halmos

For the equilibrium strategy $\overbar\pi_t=a(t)\bbeta_t$, positivity of $a$ implies that the risky-asset fraction has the same sign as the posterior mean $\bbeta_t$. Let $\pi_t^{\mathrm M}=\bbeta_t/(\gamma\sigma^2)$ denote the myopic allocation. For $0<\gamma<1$, $\alpha\ge1$, and a nonzero posterior mean, \eqref{eq:portfolio_myopic_bound} implies that
\[
|\overbar\pi_t|<|\pi_t^{\mathrm M}|, \quad t\in[0,T).
\]
Thus, in this parameter region, the equilibrium allocation is strictly smaller in absolute value than the myopic allocation.

\section{Comparative Statics}\label{sec:comparative_statics}

We examine how ambiguity preferences and posterior drift uncertainty affect the equilibrium risky-asset allocation. We first derive a sufficient condition under which the portfolio coefficient is strictly decreasing in $\alpha$. To emphasize its dependence on
$\alpha$, we write $a(t;\alpha)$ for the portfolio coefficient in~\eqref{equ:aaa}.

\begin{theorem}\label{prop:decrease}
Fix $\gamma>0$ and the market parameters, and suppose that
$\alpha_T(\gamma)<\alpha_2<\alpha_1$.
For any $t\in[0,T)$ satisfying
\[
\gamma\geq\frac{\zeta(T)(T-t)}{\sigma^2}\quad \text{i.e.,}\quad t\geq T-\frac{\gamma\sigma^2}{\zeta(T)},
\]
the portfolio coefficients in~\eqref{equ:aaa} satisfy
\begin{equation}\label{eq:portfolio_alpha_comparison}
a(t;\alpha_2)>a(t;\alpha_1).
\end{equation}
In particular, if the EU problem on $[0,T]$ is well-posed, i.e., $\gamma>\rho_T$, then $a(t;\alpha)$ is strictly decreasing in $\alpha$ on $(\alpha_T(\gamma),\infty)$ for every $t\in[0,T)$. The same conclusion holds at the boundary $\gamma=\rho_T$.
At $t=T$, both coefficients equal $1/(\gamma\sigma^2)$,
as specified in Theorem~\ref{thm:gammane1}.
\end{theorem}

\proof{\bf Proof.} See Appendix~\ref{app:decrease}.\Halmos

For a fixed nonzero posterior mean, greater ambiguity aversion
therefore strictly reduces the absolute size of both long and
short equilibrium positions over the stated time interval.

\begin{remark}\label{rmk:local_alpha_comparison}
\begin{itemize}
\item The sufficient condition in Theorem~\ref{prop:decrease} is
closely related to the well-posedness of the EU problem.
Taking the posterior distribution $\mathcal N(\bbeta_t,\zeta(t))$
as the initial belief distribution at time $t$, {we deduce} from Proposition~\ref{prop:expected_utility} and \cite{LongoMainini2018,Bis2019} that the EU problem on $[t,T]$ is well-posed if and only if
\[
\gamma>
\frac{\zeta(t)(T-t)}{\sigma^2+\zeta(t)(T-t)}
=\frac{\zeta(T)(T-t)}{\sigma^2},
\]
where the equality follows from the posterior variance formula.
Thus, the equilibrium portfolio coefficient is strictly
decreasing in $\alpha$ whenever the EU problem over the
remaining investment horizon is well-posed. This monotonicity
extends to the boundary of the EU solvability region, where
the EU problem itself is ill-posed.

\item Furthermore, if $\alpha_T(\gamma)<\alpha_2\leq\gamma$,
the existence of an equilibrium at $\alpha_2$ implies its
existence at $\alpha=\gamma$, and hence $\gamma>\rho_T$
by Proposition~\ref{prop:expected_utility}.
Consequently, the monotonicity in Theorem~\ref{prop:decrease}
holds throughout $[0,T)$ whenever at least one of the two
investors is ambiguity neutral or ambiguity seeking. {In particular, a reversal of this monotonicity is possible only when both investors are ambiguity averse and $\gamma<\zeta(T)(T-t)/\sigma^2$.}
In the static portfolio selection problem of \citet{Gollier11}, the monotone likelihood ratio ordering of model-specific return distributions is sufficient for greater ambiguity aversion to reduce risky-asset demand. Although this ordering also holds in our Gaussian setting, it is insufficient to ensure the same monotonicity in a continuous-time equilibrium with Bayesian learning, as illustrated in Section~\ref {sec:ne}.
\end{itemize}
\end{remark}

{For a fixed $t<T$, we take the posterior distribution
$\mathcal N(\bbeta_t,\zeta(t))$ as the initial belief distribution
for the investment problem on $[t,T]$. We vary the posterior
variance $\zeta(t)$ while holding the posterior mean and the
remaining investment horizon fixed.}  Whenever the candidate coefficient and the EU benchmark are both defined, the allocation admits the decomposition
\[
\overbar\pi_t
=\underbrace{\pi_t^{\mathrm M}}_{\text{Myopic allocation}}
+\underbrace{(\pi_t^{\mathrm{EU}}-\pi_t^{\mathrm M})}_{\text{Learning adjustment}}
+\underbrace{(\overbar\pi_t-\pi_t^{\mathrm{EU}})}_{\text{Ambiguity adjustment}},
\]
where $\pi_t^{\mathrm M}$ is the myopic allocation defined above and
\[
\pi_t^{\mathrm{EU}}=a(t;\gamma)\bbeta_t.
\]
For $\bbeta_t>0$, the two adjustments have the signs of $1-\gamma$ and $\gamma-\alpha$, respectively. Both signs are reversed when the posterior mean is negative. For a nonzero posterior mean, define the relative ambiguity adjustment by
\[
\frac{\overbar\pi_t-\pi_t^{\mathrm{EU}}}{\pi_t^{\mathrm{EU}}}
=\frac{a(t;\alpha)}{a(t;\gamma)}-1.
\]
We refer to $|\overbar\pi_t-\pi_t^{\mathrm{EU}}|$ as the magnitude of the ambiguity adjustment.

\begin{theorem}\label{prop:ambiguity_adjustment}
Fix $t\in[0,T)$, $\gamma>0$, $\alpha\in\mathbb R$, $\sigma>0$, 
and a nonzero posterior mean $\bbeta_t$. 
Let the posterior variance $\zeta(t)$ vary over the common 
solvability region for the {equilibrium ODE systems} on $[t,T]$ 
associated with $(\gamma,\alpha)$ and $(\gamma,\gamma)$.

If $\alpha=\gamma$, the ambiguity adjustment vanishes. 
If $\alpha>\gamma$, the relative ambiguity adjustment is 
negative and strictly decreasing in $\zeta(t)$, whereas 
if $\alpha<\gamma$, it is positive and strictly increasing 
in $\zeta(t)$. Thus, for $\alpha\ne\gamma$, the magnitude 
of the relative ambiguity adjustment is strictly increasing 
in $\zeta(t)$.

For $\alpha\ne\gamma$, the magnitude of the ambiguity 
adjustment $|\overbar\pi_t-\pi_t^{\mathrm{EU}}|$ has the 
following properties.
\begin{enumerate}
\item[(i)] If $0<\gamma\le1$, it is strictly increasing 
in $\zeta(t)$.

\item[(ii)] If $\gamma>1$ and $\alpha\ge1$, there exists 
a unique $\zeta^*>0$ in the interior of the common 
solvability region such that it is strictly increasing 
for $\zeta(t)<\zeta^*$ and strictly decreasing 
for $\zeta(t)>\zeta^*$.

\item[(iii)]
If $\gamma>1$ and $\alpha<1$, it tends to $+\infty$ as $\zeta(t)$ approaches the upper bound of the common solvability region. It either increases strictly throughout this region or has exactly two interior local extrema. In the latter case, it increases strictly to a local maximum, decreases strictly to a local minimum, and then increases strictly again. For each fixed $\gamma>1$, this pattern occurs for all $\alpha<1$ sufficiently close to $1$.

\end{enumerate}
\end{theorem}
\proof{\bf Proof.} See Appendix~\ref{app:ambiguity_adjustment}.\Halmos

\begin{table}[htbp]
\centering
\caption{Comparative statics with respect to posterior variance.}
\label{tab:ambiguityadjustment}
\small
\renewcommand{\arraystretch}{1.17}
\begin{tabular*}{\textwidth}{@{\extracolsep{\fill}}llccc@{}}
\toprule
Risk aversion & Ambiguity attitude & $|\pi_t^{\mathrm{EU}}|$ &
$\dfrac{\overbar\pi_t-\pi_t^{\mathrm{EU}}}{\pi_t^{\mathrm{EU}}}$ &
$|\overbar\pi_t-\pi_t^{\mathrm{EU}}|$\\
\midrule
$0<\gamma<1$ & Ambiguity-averse ($\alpha>\gamma$)
& $\nearrow$ & Negative ($\searrow$) & $\nearrow$\\
& Ambiguity-seeking ($\alpha<\gamma$)
& $\nearrow$ & Positive ($\nearrow$) & $\nearrow$\\
\addlinespace
$\gamma=1$ & Ambiguity-averse ($\alpha>1$)
& $\rightarrow$ & Negative ($\searrow$) & $\nearrow$\\
& Ambiguity-seeking ($\alpha<1$)
& $\rightarrow$ & Positive ($\nearrow$) & $\nearrow$\\
\addlinespace
$\gamma>1$ & Ambiguity-averse ($\alpha>\gamma$)
& $\searrow$ & Negative ($\searrow$) & $\nearrow\,\searrow$\\
& Ambiguity-seeking ($1\leq\alpha<\gamma$)
& $\searrow$ & Positive ($\nearrow$) & $\nearrow\,\searrow$\\
& Ambiguity-seeking ($\alpha<1$)
& $\searrow$ & Positive ($\nearrow$)
& $\nearrow$ or $\nearrow\,\searrow\,\nearrow$\\
\bottomrule
\end{tabular*}
\par\smallskip
\begin{minipage}{0.98\textwidth}
\footnotesize
\emph{Note.} The arrows $\nearrow$, $\searrow$, and $\rightarrow$ denote strict increase, strict decrease, and constancy, respectively, as posterior variance increases. A sequence of arrows indicates successive directions of change. All results refer to the common solvability region in Theorem~\ref{prop:ambiguity_adjustment}. When $\alpha=\gamma$, both ambiguity adjustments vanish.
\end{minipage}
\end{table}

Table~\ref{tab:ambiguityadjustment} summarizes the results of Theorem~\ref{prop:ambiguity_adjustment}. As posterior variance increases, ambiguity-averse investors take proportionally smaller risky-asset positions relative to the EU benchmark, whereas ambiguity-seeking investors take proportionally larger positions. To understand how the magnitude of the ambiguity adjustment changes, note that
\[
|\overbar\pi_t-\pi_t^{\mathrm{EU}}|
=|\pi_t^{\mathrm{EU}}|\left|\frac{\overbar\pi_t-\pi_t^{\mathrm{EU}}}{\pi_t^{\mathrm{EU}}}\right|.
\]
For $\alpha\ne\gamma$, the second factor increases strictly with posterior variance. When $0<\gamma\leq1$, the first factor is nondecreasing, so the magnitude of the ambiguity adjustment increases strictly.

When $\gamma>1$, the two factors move in opposite directions. For $\alpha\geq1$ and $\alpha\ne\gamma$, the decline in the absolute EU allocation eventually dominates, making the magnitude of the ambiguity adjustment single-peaked. For $\alpha<1$, however, this dominance can only be temporary. Whenever the adjustment is nonmonotone, the percentage decline in the absolute EU allocation outweighs the percentage increase in the relative ambiguity adjustment only over an intermediate range of posterior variance. Beyond this range, the latter effect dominates again, and the magnitude of the ambiguity adjustment tends to infinity as posterior variance approaches the upper bound
\[
\frac{\sigma^2L(\alpha,\gamma)}{(T-t)[1-L(\alpha,\gamma)]}.
\]

Next, we turn to the total risky-asset fraction $\overbar\pi_t$. We fix a positive posterior mean and vary the posterior variance. This comparison requires only the solvability of the equilibrium ODE system for $(\gamma,\alpha)$ and thus also covers cases in which the EU benchmark is unavailable.

\begin{theorem}\label{prop:portfolio_posterior_variance}
Fix $t\in[0,T)$, $\gamma>0$, $\alpha\in\mathbb R$,
$\sigma>0$, and a positive posterior mean $\bbeta_t$.
Let the posterior variance $\zeta(t)$ vary over the
solvability region of the {equilibrium ODE system} on $[t,T]$ associated with $(\gamma,\alpha)$.
Then the equilibrium risky-asset allocation $\overbar\pi_t$ has the following properties.
\begin{enumerate}
\item[(i)]
If $\alpha\geq1$ and $(\gamma,\alpha)\ne(1,1)$,
$\overbar\pi_t$ is strictly decreasing in $\zeta(t)$.
If $\gamma=\alpha=1$, it is independent of $\zeta(t)$.

\item[(ii)]
If $\alpha<1$ and $\alpha\leq\gamma\leq1$,
$\overbar\pi_t$ is strictly increasing in $\zeta(t)$.

\item[(iii)]
If $0<\gamma<\alpha<1$ or $\alpha<1<\gamma$, $\overbar\pi_t$ tends to $+\infty$ as $\zeta(t)$ approaches the upper bound of the solvability region. It either increases strictly throughout this region or has exactly two interior local extrema. In the latter case, it increases strictly to a local maximum, decreases strictly to a local minimum, and then increases strictly again. For each fixed $\gamma\ne1$, this pattern occurs for all $\alpha<1$ sufficiently close to $1$.

\end{enumerate}
\end{theorem}
\proof{\bf Proof.}
See Appendix~\ref{app:portfolio_posterior_variance}.
\Halmos

\begin{figure}[H]
\centering
\includegraphics[width=0.6\textwidth]
{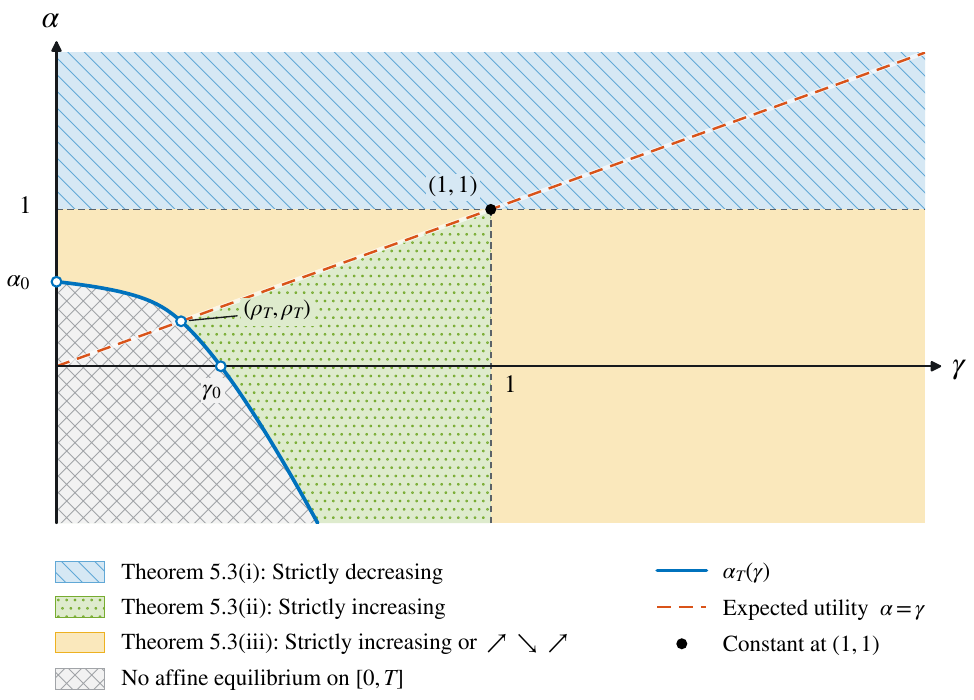}
\caption{Monotonicity of the risky-asset allocation
with respect to posterior variance in the
$(\gamma,\alpha)$-plane for a fixed positive posterior mean
at $t=0$. Here, $\alpha_0$ is defined
by~\eqref{eq:alpha0}, and $\gamma_0$ is the unique positive
solution of $\alpha_T(\gamma_0)=0$. 
}
\label{fig:portfolio_monotonicity}
\end{figure}

Figure~\ref{fig:portfolio_monotonicity} shows that the investor's ambiguity attitude alone does not determine how the risky-asset fraction responds to posterior variance. For example, when $1\leq\alpha<\gamma$, the investor is ambiguity-seeking. As posterior variance increases, she invests a larger fraction relative to the EU benchmark, yet her total risky-asset fraction decreases.
For $\alpha<1$, the risky-asset fraction increases strictly throughout the solvability region if $\alpha\leq\gamma\leq1$. Otherwise, it may first increase, then decrease, and finally increase again. For $\alpha<1<\gamma$, this pattern reflects the changing roles of learning and ambiguity seeking. At low and high levels of posterior variance, the increase in speculative demand due to ambiguity seeking more than offsets the decline in the EU allocation. Only at intermediate levels does the investor reduce her risky-asset exposure as drift uncertainty increases.

\section{Numerical Examples}\label{sec:ne}
This section examines the ambiguity adjustment under
different ambiguity preferences and illustrates the
possible failure of monotonicity in the ambiguity parameter. We use daily closing prices of the S\&P 500 index from
November 9, 2021, to November 6, 2026, obtained from
Yahoo Finance.\footnote{The data are available at
\url{https://finance.yahoo.com/quote/\%5EGSPC/history/}.} 
Based on the 1,253 daily returns, we set $\sigma=17.13\%$
and $\beta_0=10.60\%$. The approximate standard error
of the drift estimator is
$\sigma_{0,\mathrm{ref}}=\sigma/\sqrt{1253/252}\approx7.68\%$. 

\begin{figure}[H]
    \centering
    \begin{subfigure}{0.46\textwidth}
        \centering
        \includegraphics[width=\linewidth]{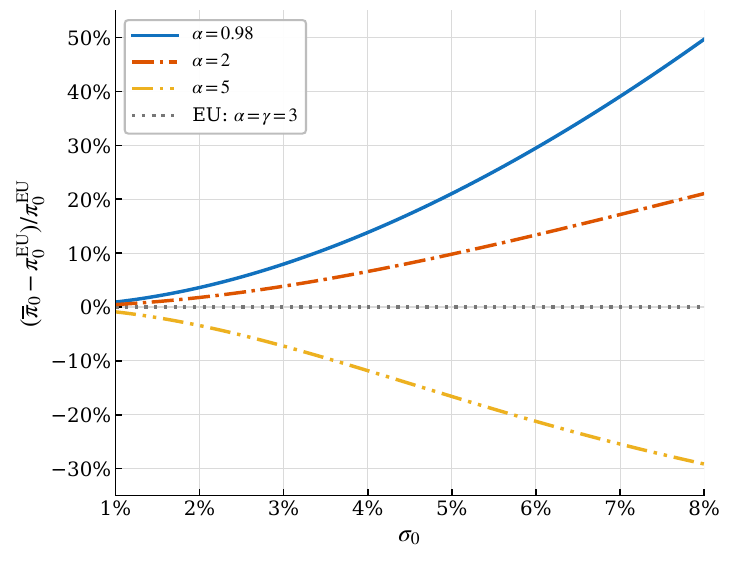}
        \caption{Relative ambiguity adjustment}
        \label{fig:relative_adjustment}
    \end{subfigure}
    \hfill
    \begin{subfigure}{0.46\textwidth}
        \centering
        \includegraphics[width=\linewidth]{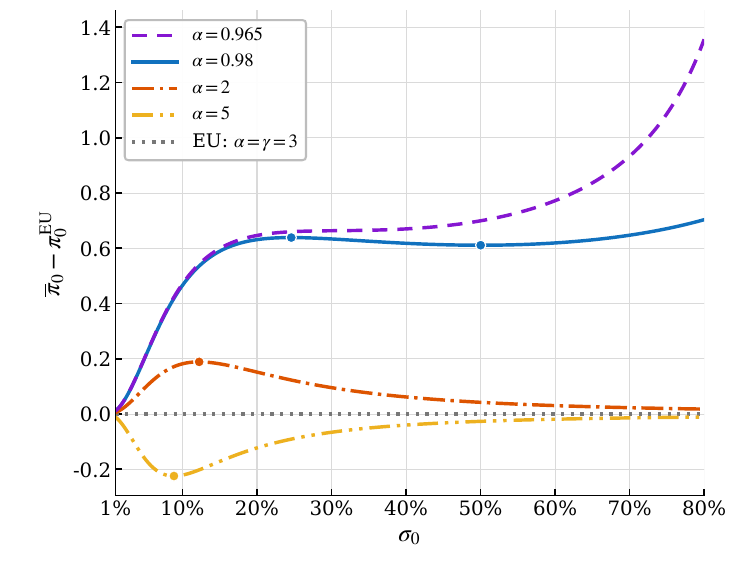}
        \caption{Ambiguity adjustment}
        \label{fig:signed_adjustment}
    \end{subfigure}
    \caption{Ambiguity adjustments as functions of prior drift uncertainty $\sigma_0$ for $\gamma=3$ and different values of $\alpha$. Panel~(b) plots the signed ambiguity adjustment. The solid dots indicate local extrema.}
    \label{fig:ambiguity_adjustment}
\end{figure}

Figure~\ref{fig:ambiguity_adjustment} illustrates the comparative statics in Theorem~\ref{prop:ambiguity_adjustment} for $\gamma>1$. We set $T=4$ years and $\gamma=3$. In panel~(a), we consider $\alpha\in\{0.98,2,5\}$ and the EU benchmark $\alpha=\gamma$ and vary $\sigma_0$ over $[1\%,8\%]$. In panel~(b), we additionally consider $\alpha=0.965$ to illustrate the two possible patterns in Theorem~\ref{prop:ambiguity_adjustment}(iii) and extend the range of $\sigma_0$ to $80\%$ to illustrate both turning points for $\alpha=0.98$. 

As shown in Figure~\ref{fig:relative_adjustment}, the relative ambiguity adjustment decreases for $\alpha=5$ and increases for $\alpha=2$ and $\alpha=0.98$. Its magnitude increases in all three cases. However, since the EU allocation decreases with $\sigma_0$ for $\gamma>1$, the magnitude of the ambiguity adjustment need not increase.

Figure~\ref{fig:signed_adjustment} shows that the magnitude of the ambiguity adjustment is single-peaked for $\alpha=2$ and $\alpha=5$, in accordance with Theorem~\ref{prop:ambiguity_adjustment}(ii).  For $\alpha=0.965$, the adjustment is strictly increasing, whereas for $\alpha=0.98$, it has a local maximum followed by a local minimum; thus it first increases, then decreases, and finally increases again. Between these two points, the decline in the EU allocation outweighs the increase in the relative ambiguity adjustment. Beyond the second point, the latter effect dominates again. This comparison demonstrates that even a small difference in ambiguity preferences can lead to different responses of the ambiguity adjustment to prior uncertainty.

We next illustrate the possible failure of monotonicity
in $\alpha$ discussed in Remark~\ref{rmk:local_alpha_comparison}.
We set $T=10$ years, $\sigma=50\%$, $\sigma_0=3\%$,
and $\gamma=0.022$, and consider two ambiguity-averse
investors with $\alpha_1=0.27$ and $\alpha_2=0.25$.
Given the low level of risk aversion, we focus on the
relative ordering of the two portfolio coefficients.

\begin{figure}[H]
    \centering
    \includegraphics[width=0.6\textwidth]{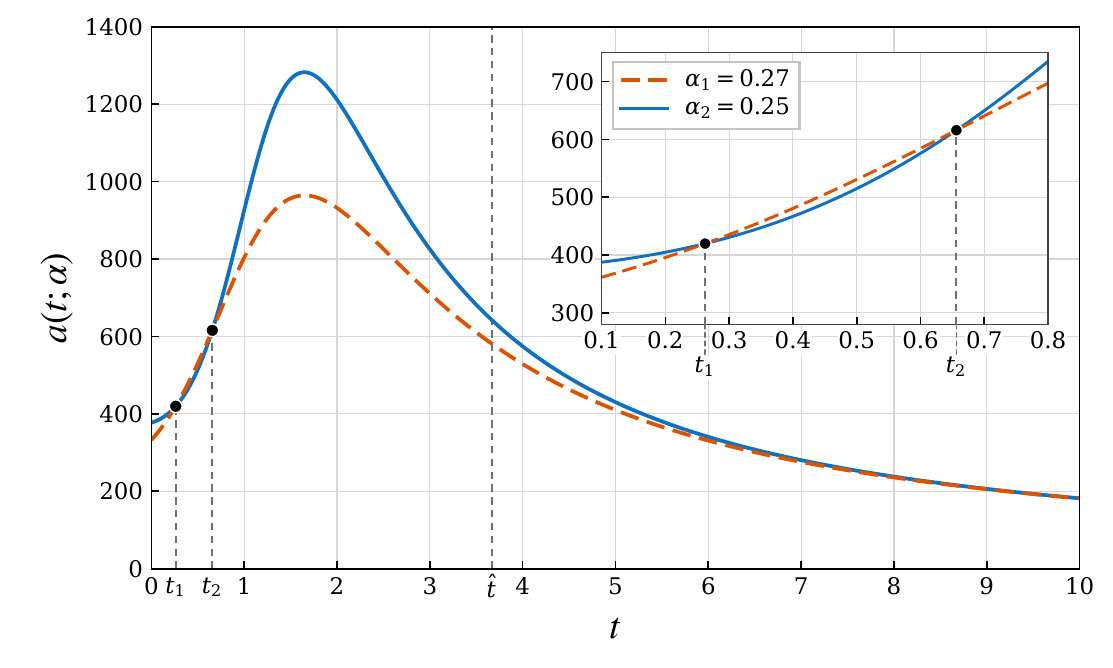}
    \caption{Portfolio coefficients of two ambiguity-averse
    investors. The solid dots indicate the two crossing points.
    Here, $t_1$ and $t_2$ denote the crossing times, and $\widehat t$ denotes the earliest time at which the sufficient condition in Theorem~\ref{prop:decrease} holds.}
    \label{fig:remark_reversal}
\end{figure}

Figure~\ref{fig:remark_reversal} shows that the two portfolio
coefficients cross twice, at $t_1\approx0.26$ and $t_2\approx0.66$.
At a common nonzero posterior mean, the more ambiguity-averse investor initially takes a smaller risky-asset position in absolute terms, takes a larger one between the two crossing times, and takes a smaller one again on $(t_2, T)$.
Both coefficients converge to the same myopic coefficient at maturity. 

Notably, both crossings occur well before the sufficient condition in Theorem~\ref{prop:decrease} is satisfied, which happens only at \(\widehat t:=T-\gamma\sigma^2/\zeta(T)\approx3.67\). For $t\in(t_2,\widehat t]$, the more ambiguity-averse investor already takes a smaller position in absolute value, even though the EU problem on $[t,T]$ is still ill-posed.

\begin{appendices}
\section{Proofs}

\setlength{\abovedisplayskip}{8.5pt plus 2pt minus 3pt}
\setlength{\belowdisplayskip}{8.5pt plus 2pt minus 3pt}

\subsection{Proof of Lemma~\ref{lem:inside_representation}}
\label{app:lem31}

The equivalence of (ii) and (iii) follows from the structure of~\eqref{equ:ode}. Once $\overbar m_1$ is determined, the remaining coefficients can be obtained successively {by solving linear equations and integrating}. Uniqueness follows from local Lipschitz continuity.

Fix $z\in\mathbb R$ and any interval $[t,T]$ on which
\eqref{equ:ode} admits a solution.
Let $G^z(s,x,\beta)$ be the right-hand side of~\eqref{eq:ans:gz} with $(t,\bbeta_t)$ replaced by $(s,\beta)$. By~\eqref{theclosedform},
\eqref{equ:ode}, and~\eqref{eq:ans:fz}, we have
$\mathcal A^{z,\overbar\pi}G^z=0$ almost everywhere
in time and $G^z(T,x,\beta)=U(x)$.

Consider the conditional system
$(\overbar X^z,\bbeta^z)$ starting from $(x,\beta)$
at time $t$. By~\eqref{equ:y},
\[
\frac{\bbeta_s^z}{\zeta(s)}
=\frac{\beta}{\zeta(t)}
+\frac{z(s-t)}{\sigma^2}
+\frac{W_s-W_t}{\sigma}.
\]
Set
\[
\theta_s=\sigma\overbar\pi_s^z+
\frac{\zeta(s)}{\sigma}
\left(\overbar m_1(s)\bbeta_s^z+
\overbar m_2(s)z+\overbar m_4(s)\right).
\]
Then $\theta_s$ is affine in $W_s-W_t$ with bounded deterministic coefficients. We write $G_s^z=G^z(s,\overbar X_s^z,\bbeta_s^z)$. Applying It\^{o}'s formula, treating the absolutely continuous coefficients $\overbar m_i$ as finite-variation processes, gives
\[
\rd G_s^z=
\begin{cases}
(1-\gamma)G_s^z\theta_s\,\rd W_s,
&\gamma\ne1,\\
\theta_s\,\rd W_s,
&\gamma=1.
\end{cases}
\]
For $\gamma\ne1$, $G_s^z/G_t^z$ is a true martingale
by Bene\v{s}'s condition
(see \citet[Corollary~3.5.16]{KaratzasShreve1991}).
For $\gamma=1$, the martingale property follows from the square integrability of $\theta$. The terminal condition then implies that $G^z(t,x,\beta)$ is the expected terminal utility for the conditional system starting from $(x,\beta)$ at time $t$. Holding the observed price history up to time $t$ fixed and setting $\beta=\bbeta_t$ yields~\eqref{eq:ans:gz}. Then, (ii) implies (i).

Conversely, suppose that $g^z(0,x_0;\overbar\pi)$ is finite for some $x_0>0$ and $z\in\mathbb R$. For $\gamma=1$,
the first equation of~\eqref{equ:ode} is linear.
Suppose $\gamma\ne1$ and its maximal interval of
existence is $(t_*,T]$ with $t_*\geq0$.
Since $|\overbar m_1(s)|\to\infty$ as $s\downarrow t_*$
and $(1/\overbar m_1)'$ is bounded near $t_*$
by~\eqref{equ:ode}, we have
$|\overbar m_1(s)|\geq c/(s-t_*)$ near $t_*$.

For the conditional process starting from
$(x_0,\beta_0)$ at time zero, let
\[
M_s=\mathbf E\left[
(\overbar X_T^z)^{1-\gamma}\mid\mathcal F_s^W
\right].
\]
By the preceding representation,
$\rd M_s=(1-\gamma)M_s\theta_s\,\rd W_s$
on every $[t,T]$ with $t>t_*$.
Since $\log\overbar X_T^z\in L^1$,
It\^{o}'s formula and Jensen's inequality give
\[
\frac{(1-\gamma)^2}{2}
\int_t^T\mathbf E[\theta_s^2]\,\rd s
=\mathbf E[\log M_t]-\mathbf E[\log M_T]
\leq\log\mathbf E[M_T]-\mathbf E[\log M_T]
<\infty.
\]
However, for $s$ sufficiently close to $t_*$,
\[
\mathbf E[\theta_s^2]
\geq\var(\theta_s)
=\frac{s\zeta(s)^2}{\sigma^2}
\left(\sigma a(s)+\frac{\zeta(s)}{\sigma}
\overbar m_1(s)\right)^2
\geq\frac{c's}{(s-t_*)^2},
\]
which is not integrable at $t_*$, a contradiction.
Thus (i) implies (iii).

Finally, every $\overbar\pi\in\mathcal D\cap\Pi$ satisfies (i) by Definition~\ref{def:admissible}.

\Halmos

\subsection{Proof of Theorem~\ref{thm:gammane1}}\label{app:maintheorem}

Since $\overbar\pi\in\mathcal D\cap\Pi$, Lemma~\ref{lem:inside_representation}
and Corollary~\ref{cor:m3} imply that the policy evaluation
ODE system~\eqref{equ:ode} admits a unique solution on $[0,T]$
and that $\ell_3(t)>0$ for all $t\in[0,T]$.

For any constant $k\in\mathbb R$, replacing $b$ by
$b+k\mathds{1}_{[t,t+h)}$ leaves the first three coefficients
$\overbar m_1,\overbar m_2,\overbar m_3$ in~\eqref{equ:ode}
unchanged. The remaining coefficients can be obtained
successively on $[0,T]$ by solving linear ODEs and integrating
known functions.  Thus, $\ell_3$ remains unchanged, and Corollary~\ref{cor:m3} implies that $\overbar\pi^{t,h,k}$ is admissible.

For $k\in L^\infty(\mathcal F_t^S)$, condition on $\mathcal F_t^S$ and define $\Delta m_i(s)=\overtilde m_i(s)-\overbar m_i(s)$ for $s\in[t,T]$ and $i=4,5,6$. The two systems \eqref{equ:ode} and \eqref{equ:odetilde} have identical coefficients and terminal conditions on $[t+h,T]$, so $\Delta m_i(s)=0$ there. The linear equation for $\Delta m_4$, together with $\Delta m_4(t+h)=0$, gives $\sup_{s\in[t,t+h]}|\Delta m_4(s)|\le Ch\|k\|_\infty$ for a constant $C$ independent of $h$, so terms involving $\Delta m_4$ contribute $O(h^2)$ after integration.

Integrating the coefficient differences backward from $t+h$ to $t$ and using the right-continuity of $a$ and $b$ yields
\[
\begin{aligned}
\lim_{h\downarrow0}\frac{\Delta m_4(t)}h&=[(1-\gamma)\zeta \overbar m_1-\gamma\sigma^2 a]k,\\
\lim_{h\downarrow0}\frac{\Delta m_5(t)}h&=[1+(1-\gamma)\zeta \overbar m_2]k,\\
\lim_{h\downarrow0}\frac{\Delta m_6(t)}h&=[(1-\gamma)\zeta \overbar m_4-\gamma\sigma^2 b]k-\tfrac12\gamma\sigma^2k^2.
\end{aligned}
\]

Admissibility and Corollary~\ref{cor:m3} give $\ell_3>0$. The map $\log\circ V^{-1}$ has a finite positive derivative at $J(t,x;\overbar\pi)$, so it preserves the sign of the first variation. By \eqref{equ:J} and \eqref{equ:Jh}, its increment is
\[
\log\frac{V^{-1}(J(t,x;\overbar\pi^{t,h,k}))}{V^{-1}(J(t,x;\overbar\pi))}
=\bbeta_t\Delta m_4+
\frac{\ell_2\bbeta_t+\ell_5}{\ell_3}\Delta m_5+
\Delta m_6+\frac{1-\alpha}{2\ell_3}(\Delta m_5)^2 .
\]
This also follows from \eqref{equ:Jhalpha1*} and \eqref{equ:Jhalpha1} for $\alpha=1$, when $\ell_2=\ell_3$ and $\ell_5=0$. Dividing by $h$ and passing to the limit gives
\[
\begin{aligned}
&\left\{(1-\gamma)\zeta \overbar m_1+[1+(1-\gamma)\zeta \overbar m_2]\frac{\ell_2}{\ell_3}-\gamma\sigma^2 a\right\}\bbeta_t k\\
&\quad+\left\{(1-\gamma)\zeta \overbar m_4+[1+(1-\gamma)\zeta \overbar m_2]\frac{\ell_5}{\ell_3}-\gamma\sigma^2 b\right\}k-\tfrac12\gamma\sigma^2 k^2.
\end{aligned}
\]
At equilibrium, this quadratic is almost surely nonpositive
for all rational $k$, hence for all $k\in\mathbb R$ by continuity.
Its linear coefficient must vanish. Since
$\operatorname{Var}(\bbeta_t)=\sigma_0^2-\zeta(t)>0$ for $t>0$,
both deterministic expressions in braces vanish, and the
identities extend to $t=0$ by right-continuity.

Setting $m_i=\overbar m_i$ for $i=1,2,3$, we obtain~\eqref{equ:aaa} from the first identity.
Substituting~\eqref{equ:aaa} into the first three equations of~\eqref{equ:ode} yields~\eqref{equ:ode2}. Since $\ell_5=(1-\alpha)\overbar m_5$ and
$\min_{[0,T]}\ell_3>0$, the second identity expresses $b$
linearly in $\overbar m_4,\overbar m_5$ with bounded coefficients.
The fourth and fifth equations of \eqref{equ:ode} thus
form a homogeneous linear system with zero terminal
conditions, yielding $\overbar m_4=\overbar m_5=0$ and $b=0$ on $[0,T)$.

Conversely, suppose that the admissible affine strategy satisfies $b=0$ and that $a$ is given by~\eqref{equ:aaa} through a solution of~\eqref{equ:ode2}.
By~\eqref{eq:evaluation_at_equilibrium}, we have $\overbar m_i=m_i$ for $i=1,2,3$ and
$\overbar m_4=\overbar m_5=0$. The first variation of the transformed objective
reduces to $-\frac12\gamma\sigma^2 k^2\leq0$.
Since the inverse transformation has a positive derivative,~\eqref{mv1} holds along every admissible spike sequence in Definition~\ref{def:equilibrium}.
\Halmos

\subsection{Proof of Lemma~\ref{lem:scalar_reduction}}
\label{app:lem}

\textit{Step 1. Reduction to a scalar equation.}

We first verify the identity~\eqref{eq:n1n3}. On a neighborhood of $s=0$ where $C_\gamma(s)$ and $n_3(s)$ are strictly positive, differentiating with respect to $s$ and using \eqref{eq:scalar_normalized_system} and $\tau'(s)=C_\gamma(s)/(\gamma n_3(s))$ give
\[
\frac{\rd}{\rd s}\left[
e^{(\alpha-\gamma)\tau(s)}
\frac{\left[1+n_2(s)\right]C_\alpha(s)-n_1(s)n_3(s)}{C_\gamma(s)}
\right]=0.
\]
By the initial conditions, the expression in brackets is identically equal to one, which proves \eqref{eq:n1n3}. Substituting this identity into the equation for $n_2$ yields the scalar Riccati equation~\eqref{eq:scalar_reduction}. Since $\widehat n_3(\tau)=n_3(s(\tau))$, the chain rule gives
\[
\frac{\rd}{\rd\tau}\log\widehat n_3(\tau)
=-\gamma\left[\frac{C_\alpha(\tau)}{C_\gamma(\tau)}+(1-\alpha)n(\tau)\right],
\quad
s'(\tau)=\frac{\gamma\widehat n_3(\tau)}{C_\gamma(\tau)}.
\]
Integrating these equations yields \eqref{eq:n3}--\eqref{eq:stau} on the local interval.

\medskip\noindent
\textit{Step 2. Global existence and positivity.}

The right-hand side of \eqref{eq:scalar_reduction} is continuous in $\tau$ and locally Lipschitz in $n$. Since $n(0)=0$ and the right-hand side at $n=0$ is $e^{-(\alpha-\gamma)\tau}>0$, we have $n(\tau)>0$ for every $\tau>0$ in its maximal interval of existence.

We next show that $C_\gamma(\tau)$ and $C_\alpha(\tau)$ remain strictly positive and that
\begin{equation}\label{eq:scalar_positive_h}
H(\tau)\triangleq\left[1+n(\tau)\right]C_\alpha(\tau)
-C_\gamma(\tau)e^{-(\alpha-\gamma)\tau}>0,\quad \tau>0.
\end{equation}
By \eqref{eq:scalar_reduction}, we have $n'(\tau)=C_\gamma(\tau)C_\alpha(\tau)-H(\tau)$. Differentiating $H(\tau)$, we obtain
\[
H'(\tau)=C_\gamma(\tau)C_\alpha(\tau)^2
+\left[\gamma-(1+\gamma)C_\alpha(\tau)+(1-\gamma)e^{-(\alpha-\gamma)\tau}\right]H(\tau).
\]

Suppose that $\tau_*>0$ is the first time at which either $C_\gamma(\tau)$ or $C_\alpha(\tau)$ vanishes. Since $H(0)=0$ and the inhomogeneous term of the above linear equation is strictly positive on $[0,\tau_*)$, we have $H(\tau_*)>0$.
Consequently,
\[
n'(\tau_*)=-H(\tau_*)<0.
\]
However, by \eqref{eq:scalar_auxiliary}, the vanishing of either $C_\gamma(\tau_*)$ or $C_\alpha(\tau_*)$ implies that $n(\tau)$ reaches a positive level from below for the first time at $\tau_*$, so $n'(\tau_*)\geq0$, a contradiction.
Thus $C_\gamma(\tau)$ and $C_\alpha(\tau)$ remain strictly positive, and the same linear equation gives $H(\tau)>0$ for all $\tau>0$ in the maximal interval of existence.

Finally, by \eqref{eq:scalar_reduction},
\[
n'(\tau)\leq C_\gamma(\tau)e^{-(\alpha-\gamma)\tau}
\leq\left[1+n(\tau)\right]e^{-(\alpha-\gamma)\tau}.
\]
Gronwall's inequality excludes finite-time explosion, proving part~(i).

\medskip\noindent
\textit{Step 3. Reconstruction in the original time variable.}

By Step~2, the functions $\widehat n_3(\tau)$ and $s(\tau)$ defined by \eqref{eq:n3}--\eqref{eq:stau} exist for all $\tau\geq0$, with $\widehat n_3(\tau)>0$ and $s'(\tau)=\gamma\widehat n_3(\tau)/C_\gamma(\tau)>0$.
Hence $s$ maps $[0,\infty)$ bijectively onto $[0,s_\infty)$ and has a continuously differentiable inverse, proving part~(ii).

Using this inverse, define $n_1$, $n_2$, and $n_3$ on $[0,s_\infty)$ by
\[
n_1(s(\tau))=\frac{H(\tau)}{\widehat n_3(\tau)},\quad
n_2(s(\tau))=n(\tau),\quad
n_3(s(\tau))=\widehat n_3(\tau).
\]
By the equations for $H(\tau)$ and $\widehat n_3(\tau)$,
\[
\frac{\rd}{\rd\tau}\left(\frac{H(\tau)}{\widehat n_3(\tau)}\right)
=\frac{C_\gamma(\tau)^2C_\alpha(\tau)^2-(1-\gamma)H(\tau)^2}
{C_\gamma(\tau)\widehat n_3(\tau)}.
\]
Dividing by $s'(\tau)$ gives the first equation in \eqref{eq:scalar_normalized_system}.
The other two equations follow similarly from the equations for $n(\tau)$ and $\widehat n_3(\tau)$.
Integrating the third equation yields
\begin{equation}\label{eq:scalar_clock_identity}
\widehat n_3(\tau)+s(\tau)
+(1-\alpha)\int_0^\tau n(u)\left[1+C_\gamma(u)\right]s'(u)\,\rd u=1.
\end{equation}

At $\tau=\tau_t$, the integral in \eqref{eq:scalar_clock_identity} equals $\zeta(T)m_3(t)$ by \eqref{eq:scalar_reconstruction}.
Since $1-s(\tau_t)=\zeta(T)/\zeta(t)$, this proves \eqref{eq:scalar_denominator}.
Reversing \eqref{eq:scalar_normalization} gives the first two equations of \eqref{equ:ode2}.
Differentiating the integral for $m_3(t)$ gives
\[
\sigma^2m_3'(t)=-n(\tau_t)\left[1+C_\gamma(\tau_t)\right],
\]
which verifies the third equation of \eqref{equ:ode2}, including the case $\alpha=1$.

Whenever $\zeta(T)(T-t)/\sigma^2<s_\infty$, the above construction gives a $C^1$ solution on $[t,T]$ with the required terminal values since $\tau_T=0$.
Local Lipschitz continuity under \eqref{eq:ode_positive_denominator} gives uniqueness.
In particular, the solution exists on $[0,T]$ if $\rho_T<s_\infty$.

Conversely, suppose $s_\infty\leq\rho_T$ and that the equilibrium ODE system admits a solution on $[0,T]$.
Its normalized coefficients then extend continuously to $s=s_\infty$, with $n_3(s)>0$ on $[0,s_\infty]$ by \eqref{eq:ode_positive_denominator}.
By uniqueness, they coincide with the reconstructed coefficients for $0\leq s<s_\infty$.
In particular, $C_\gamma(s)$ is bounded and $n_3(s)$ is bounded away from zero on $[0,s_\infty]$.
Hence
\[
\tau(s)=\int_0^s\frac{C_\gamma(v)}{\gamma n_3(v)}\,\rd v
\]
remains bounded as $s\uparrow s_\infty$.
However, since $\tau(s)$ is the inverse of the function defined in \eqref{eq:stau}, we have $\tau(s)\to\infty$ as $s\uparrow s_\infty$, a contradiction.
This proves part~(iii).
\Halmos

\subsection{Proof of Proposition~\ref{prop:alphageq1}}
\label{app:alphageq1}

Fix $\alpha\geq1$. We first establish a uniform upper
bound for $C_\gamma$. For $\gamma\geq1$, we have
$C_\gamma\leq1$. If $0<\gamma<1$, then
\eqref{eq:scalar_reduction} gives
\[
\frac{\mathrm d}{\mathrm d\tau}\log C_\gamma
\leq (1-\gamma)e^{-(\alpha-\gamma)\tau},
\quad
C_\gamma(\tau)\leq
\exp\left(\frac{1-\gamma}{\alpha-\gamma}\right).
\]

By \eqref{eq:scalar_clock_identity}, $\widehat n_3+s$
is identically equal to one for $\alpha=1$ and strictly
increasing from one for $\alpha>1$. In particular,
$s_\infty\leq1$ for $\alpha=1$ since $\widehat n_3>0$.
If $s_\infty<1$, or if $s_\infty=1$ and $\alpha>1$,
then $\liminf_{\tau\to\infty}\widehat n_3(\tau)>0$.
The uniform upper bound on $C_\gamma$, together with
$s'=\gamma\widehat n_3/C_\gamma$, implies
$\liminf_{\tau\to\infty}s'(\tau)>0$, contradicting
the finiteness of $s_\infty$.
Thus $s_\infty=1$ for $\alpha=1$ and $s_\infty>1$
for $\alpha>1$. Since $\rho_T<1\leq s_\infty$,
the result follows from Lemma~\ref{lem:scalar_reduction}.
\Halmos

\subsection{Proof of Lemma~\ref{lem:L}}
\label{app:lemL}

\textit{Step 1. Continuity and an auxiliary Riccati equation.}
Fix $\alpha<1$ and $\gamma>0$. The ratio $C_\alpha/C_\gamma$ is bounded below by $c>0$, where $c=1$ if $\gamma\ge1$ and $c=\min\{1,(1-\alpha)/(1-\gamma)\}$ otherwise. Since $1-\alpha>0$ and $n\ge0$, \eqref{eq:n3} gives $0<\widehat n_3(\tau)\le e^{-\gamma c\tau}$. Differentiating with respect to $\tau$ and using \eqref{eq:scalar_reduction}--\eqref{eq:stau}, we obtain
\[
\left(s+\frac{\widehat n_3}{C_\alpha}\right)'
=-\frac{(1-\alpha)e^{(\gamma-\alpha)\tau}\widehat n_3C_\gamma}{C_\alpha^2}<0.
\]
For every $\T>0$, define
\[
L_\T\triangleq s(\T)+\frac{\widehat n_3(\T)}{C_\alpha(\T)}.
\]
Then, by~\eqref{eq:L}, we have
$0<s(\mathcal T)<L(\alpha,\gamma)<L_{\mathcal T}<1$. For each fixed $\T>0$, both $s(\T)$ and $L_\T$ are continuous in $(\alpha,\gamma)$ by continuous dependence of ODE solutions on parameters. Since $L(\alpha,\gamma)=\sup_{\T>0}s(\T)=\inf_{\T>0}L_\T$, $L$ is both lower and upper semicontinuous and hence jointly continuous.

To study the dependence of $L$ on the preference parameters, define
\[
K_\T(\tau)=\frac{1}{C_\gamma(\tau)}
\left[\frac{\widehat n_3(\tau)}{L_\T-s(\tau)}-C_\alpha(\tau)\right],\qquad 0\le\tau\le\T.
\]
Differentiating $K_\T$ and using the equations for $\widehat n_3$, $s$, and $n$, we obtain
\[
K_\T'=\gamma K_\T(1+K_\T)
-e^{(\gamma-\alpha)\tau}[(1-\gamma)K_\T+1-\alpha],
\quad K_\T(\T)=0.
\]
The right-hand side is strictly negative at $K_\T=0$ and, if $\gamma>1$, strictly positive at $K_\T=(1-\alpha)/(\gamma-1)$. Applying the comparison principle in reversed time gives $K_\T(\tau)>0$ for $0\le\tau<\T$. Moreover, if $\gamma>1$, then $0\le K_\T(\tau)<(1-\alpha)/(\gamma-1)$ for $0\le\tau\le\T$. Since $L_\T\downarrow L$ and $L-s(\tau)>0$ for every
finite $\tau$, $K_\T$ increases to
\[
K(\tau)=\frac{1}{C_\gamma(\tau)}
\left[\frac{\widehat n_3(\tau)}{L-s(\tau)}
-C_\alpha(\tau)\right],
\]
with convergence locally uniform on $[0,\infty)$. Passing to the limit in the integral form of the Riccati
equation shows that $K$ satisfies the same equation, with
$K\geq0$ and, for $\gamma>1$,
$K\leq(1-\alpha)/(\gamma-1)$.
Equality at either bound at any finite $\tau$ would,
by the sign of $K'$ at that point, violate the corresponding
inequality immediately thereafter.
Thus, both inequalities are strict, and evaluating
$K$ at $\tau=0$ gives the representation of $L$.
In summary,
\[
L(\alpha,\gamma)=\frac{1}{1+K(0)},\quad
K>0,\quad
K<\frac{1-\alpha}{\gamma-1}\quad\text{if }\gamma>1.
\]

\medskip\noindent
\textit{Step 2. Monotonicity in $\alpha$ and $\gamma$.}
It suffices to show that $K(0;\alpha,\gamma)$
is strictly decreasing in each of $\alpha$ and $\gamma$.

\smallskip\noindent
\emph{Monotonicity in $\alpha$.}
Fix $\gamma>0$ and $\alpha_1<\alpha_2<1$. By Step~1,
\[
(1-\gamma)K_\T(\tau;\alpha_2)+1-\alpha_2>0.
\]
Replacing $\alpha_2$ by $\alpha_1$ strictly increases
the bracket and does not decrease the exponential factor.
Thus, evaluated at $K_\T(\tau;\alpha_2)$, the right-hand
side of the Riccati equation is strictly smaller for
$\alpha_1$ than for $\alpha_2$.
Backward comparison and passage to the limit as
$\T\to\infty$ give
$K(\tau;\alpha_1)\geq K(\tau;\alpha_2)$.
Equality at any finite $\tau$ would imply a strictly
negative derivative of their difference, contradicting
its nonnegativity.
Hence $K(0;\alpha,\gamma)$ is strictly decreasing in
$\alpha$, and $L(\alpha,\gamma)$ is strictly increasing
in $\alpha$.

\smallskip\noindent
\emph{Monotonicity in $\gamma$.}
Fix $\alpha<1$. For $\gamma\ne\alpha$, introduce the rescaled time variable $u=|\gamma-\alpha|\tau$ and define $Y_\gamma(u)=e^{-(\gamma-\alpha)\tau}K(\tau)$. {Then $Y_\gamma(0)=K(0)$, and the exponential factor $e^{(\gamma-\alpha)\tau}$ in the Riccati equation for $K$ becomes $e^u$ for $\gamma>\alpha$ and $e^{-u}$ for $\gamma<\alpha$.} 
For the finite-horizon approximations, fix $U>0$ and set $\T=U/|\gamma-\alpha|$. Define
\[
Y_{\gamma,U}(u)
=e^{-(\gamma-\alpha)\tau}K_\T(\tau),
\quad \tau=\frac{u}{|\gamma-\alpha|},
\quad 0\leq u\leq U.
\]
Then $Y_{\gamma,U}(U)=0$, and by Step~1,
$Y_{\gamma,U}(u)\uparrow Y_\gamma(u)$ as $U\to\infty$
for each fixed $u\geq0$.

\emph{Case 1. $\gamma>\alpha$.} The transformed equation is
\[
\frac{\rd Y_\gamma}{\rd u}
=e^uY_\gamma(1+Y_\gamma)
-\frac{[1-\alpha(1+Y_\gamma)](1+e^uY_\gamma)}{\gamma-\alpha}.
\]
If $\alpha\le0$, nonnegativity of $Y_\gamma$ immediately gives $1-\alpha(1+Y_\gamma)>0$. For $0<\alpha<1$, the right-hand side is positive at $(1-\alpha)/\alpha$, so backward comparison gives the corresponding upper bound for the finite-terminal-time solutions. Passing to the limit yields $Y_\gamma\le(1-\alpha)/\alpha$. Equality at a finite time would violate this bound immediately afterwards, so the inequality is strict. For fixed $u$ and a solution value satisfying $1-\alpha(1+Y)>0$, the transformed vector field is strictly increasing in $\gamma$. 
For $0<\gamma_1<\gamma_2$ with $\alpha<\gamma_1$, backward comparison on $[0,U]$ and passage to the limit give $Y_{\gamma_1}(u)\geq Y_{\gamma_2}(u)$ for all $u\geq0$. Equality at any finite $u$ would imply a strictly negative derivative of $Y_{\gamma_1}-Y_{\gamma_2}$, contradicting its nonnegativity. Hence $Y_{\gamma_1}(0)>Y_{\gamma_2}(0)$.

\emph{Case 2. $0<\gamma<\alpha<1$.} The transformed equation becomes
\[
\frac{\rd Y_\gamma}{\rd u}
=\frac{[\alpha(1+Y_\gamma)-1]
(1+e^{-u}Y_\gamma)}{\alpha-\gamma}
-e^{-u}Y_\gamma(1+Y_\gamma).
\]
At $Y_\gamma=(1-\gamma)/\gamma$, the right-hand side
equals $1/\gamma>0$, so backward comparison and passage
to the limit yield $Y_\gamma<(1-\gamma)/\gamma$.
The limiting solution also satisfies
$Y_\gamma>(1-\alpha)/\alpha$.
Indeed, at or below this level,
\[
(\alpha-\gamma)\frac{\rd Y_\gamma}{\rd u}
<\alpha Y_\gamma-(1-\alpha),
\]
which forces $Y_\gamma$ to become negative in finite time,
contradicting its positivity.

For $Y>(1-\alpha)/\alpha$, the right-hand side is
strictly increasing in $\gamma$. Fix
$0<\gamma_1<\gamma_2<\alpha$. If
$Y_{\gamma_2}-Y_{\gamma_1}$ were nonnegative at some $u$,
it would remain strictly positive thereafter, since its
derivative is strictly positive at equality.
For $\gamma=\gamma_1$, the derivative of the right-hand
side with respect to $Y$ is bounded below, uniformly
for $Y\geq0$ and sufficiently large $u$, by
\[
\frac{\alpha-(1-\gamma_1)e^{-u}}{\alpha-\gamma_1}
\geq\frac{\alpha}{2(\alpha-\gamma_1)}>0.
\]
By the mean value theorem, the difference would then
grow exponentially, contradicting the boundedness of
both solutions. Hence $Y_{\gamma_1}(0)>Y_{\gamma_2}(0)$.

For $0<\alpha<1$, the bounds at $u=0$ imply
$L(\alpha,\gamma)<\alpha$ if $\gamma<\alpha$ and
$L(\alpha,\gamma)>\alpha$ if $\gamma>\alpha$.
By continuity, $L(\alpha,\alpha)=\alpha$.
This proves \eqref{eq:lemL} and establishes strict
monotonicity in $\gamma$ across $\gamma=\alpha$.

\medskip\noindent
\textit{Step 3. Endpoint limits.}
For $\alpha\leq\gamma$, the positivity of the bracket
in Step~1 and $e^{(\gamma-\alpha)\tau}\geq1$ imply
\[
K_\T'\leq
\gamma K_\T^2+(2\gamma-1)K_\T-(1-\alpha).
\]
In reversed time, the solution of the corresponding
equation starting from zero increases to its positive
equilibrium. Backward comparison and passage to the
limit yield
\[
K(0)\geq
\frac{1-2\gamma+\sqrt{1+4\gamma(\gamma-\alpha)}}{2\gamma},
\quad
L(\alpha,\gamma)\leq
\frac{2\gamma}{1+\sqrt{1+4\gamma(\gamma-\alpha)}}
\to0\quad(\alpha\to-\infty).
\]
In the inequality $s(\T)<L(\alpha,\gamma)<1$, first let 
$\alpha\uparrow1$ and then $\T\to\infty$.
Continuous dependence on $\alpha$ for finite $\T$, together with $s_\infty=1$ at $\alpha=1$ by Appendix~\ref{app:alphageq1}, yields
$L(\alpha,\gamma)\to1$.
For $\gamma>1$, the lower bound
$L(\alpha,\gamma)>(\gamma-1)/(\gamma-\alpha)$
from Step~1 implies $L(\alpha,\gamma)\to1$
as $\gamma\to\infty$.

Finally, for $0<\gamma<\alpha<1$, using
$\gamma K_\T(1+K_\T)\geq0$ and integrating the resulting
linear differential inequality backward, we obtain
\[
K_\T(0)\leq K(0)\leq
\frac{1-\alpha}{1-\gamma}
\left[
\exp\left(\frac{1-\gamma}{\alpha-\gamma}\right)-1
\right].
\]
For fixed $\T$, continuous dependence on $\gamma$
and the explicit solution of the limiting equation
at $\gamma=0$ give
\[
\lim_{\gamma\downarrow0}K_\T(0)
=(1-\alpha)
\left[
\exp\left(\frac{1-e^{-\alpha\T}}{\alpha}\right)-1
\right].
\]
Letting $\gamma\downarrow0$ and then $\T\to\infty$
in the preceding bounds yields
\[
\lim_{\gamma\downarrow0}K(0)
=(1-\alpha)(e^{1/\alpha}-1),
\]
which gives the stated limit of $L$.
For $\alpha\leq0$, monotonicity in $\alpha$ gives
$0<L(\alpha,\gamma)<L(\varepsilon,\gamma)$
for any $\varepsilon\in(0,1)$.
Letting $\gamma\downarrow0$ and then
$\varepsilon\downarrow0$ yields
$L(\alpha,\gamma)\to0$.
\Halmos

\subsection{Proof of Proposition~\ref{prop:alpha<1}}
\label{app:alpha<1}

For $\alpha<1$, Lemma~\ref{lem:scalar_reduction} implies that the
equilibrium ODE system admits a unique solution with a positive
denominator on $[0,T]$ if and only if $\rho_T<L(\alpha,\gamma)$.

The left-hand side of \eqref{eq:alpha0} is strictly
increasing from zero to one on $(0,1)$ and is strictly
less than $\alpha_0$, since
$e^{1/\alpha_0}>1+1/\alpha_0$.
Hence \eqref{eq:alpha0} has a unique solution
$\alpha_0\in(\rho_T,1)$.
By Lemma~\ref{lem:L}, $L(\cdot,\gamma)$ is a continuous
strictly increasing bijection from $(-\infty,1)$ onto
$(0,1)$. Thus
$L(\alpha_T(\gamma),\gamma)=\rho_T$
defines a unique threshold, and solvability is equivalent
to $\alpha>\alpha_T(\gamma)$.
Since $L$ is jointly continuous and strictly monotonic in both arguments, $\alpha_T$ is continuous and strictly decreasing.

Finally, since
$L(\alpha_0,\gamma)>L(\alpha_0,0^+)=\rho_T$,
we have $\alpha_T(\gamma)<\alpha_0$.
For any fixed $\alpha<\alpha_0$, Lemma~\ref{lem:L}(iii)
gives
\[
\lim_{\gamma\downarrow0}L(\alpha,\gamma)
<\rho_T<
\lim_{\gamma\to\infty}L(\alpha,\gamma).
\]
Consequently, $\alpha_T(\gamma)>\alpha$ for sufficiently
small $\gamma$ and $\alpha_T(\gamma)<\alpha$ for
sufficiently large $\gamma$. Together with
$\alpha_T(\gamma)<\alpha_0$, this yields
\[
\lim_{\gamma\downarrow0}\alpha_T(\gamma)=\alpha_0,
\quad
\lim_{\gamma\to\infty}\alpha_T(\gamma)=-\infty.
\]
\Halmos

\subsection{Proof of Proposition~\ref{prop:expected_utility}}
\label{app:expected_utility}

For $\alpha=\gamma$, \eqref{eq:scalar_reduction}
and \eqref{eq:n3} give
$n'=C_\gamma(1-\gamma n)$ and
$\widehat n_3'/\widehat n_3=-\gamma C_\gamma$.
Consequently, $(\log(C_\gamma/\widehat n_3))'=1$, and hence
\[
\frac{C_\gamma}{\widehat n_3}=e^\tau,
\quad s(\tau)=\gamma(1-e^{-\tau}).
\]
Since $s_\infty=\gamma$, Lemma~\ref{lem:scalar_reduction}
implies that the {equilibrium ODE system} is solvable on
$[0,T]$ if and only if $\rho_T<\gamma$.

Returning to the variable $s$, we have
$n_3(s)=\widehat n_3(\tau(s))$.
Since \eqref{eq:n1n3} reduces to
$n_1n_3=n_2C_\gamma$, it follows from
\eqref{equ:aaa} and \eqref{eq:scalar_normalization} that
\[
\frac{\gamma\sigma^2a(t)}{1-s}
=\frac{C_\gamma^2}{n_3}-(1-\gamma)n_1
=\frac{C_\gamma}{n_3}
=e^\tau
=\frac{\gamma}{\gamma-s}.
\]
Substituting $s=\zeta(T)(T-t)/\sigma^2$ into the
above identity yields \eqref{eq:expected_utility_coefficient}.
\Halmos

\subsection{Proof of Proposition~\ref{prop:portfolio_bounds}}
\label{app:portfolio_bounds}

Using the normalized variables in \eqref{eq:scalar_normalization}
and the invariant \eqref{eq:n1n3},
we rewrite \eqref{equ:aaa} as
\begin{equation}\label{eq:scalar_portfolio_proof}
\begin{aligned}
\sigma^2a(t)
&=\frac{1-s}{\gamma}
\left[
\frac{C_\gamma C_\alpha}{n_3}-(1-\gamma)n_1
\right]=\frac{1-s}{\gamma n_3}
\left[
\gamma C_\alpha
+(1-\gamma)C_\gamma e^{-(\alpha-\gamma)\tau_t}
\right],
\end{aligned}
\end{equation}
where $s=\zeta(T)(T-t)/\sigma^2$ and  $\tau_t=\tau(s)$.
Positivity of $a$ follows from the second expression
for $\gamma\leq1$ and from the first for $\gamma>1$,
since $n_1\geq0$ by \eqref{eq:scalar_positive_h}.
Continuity and boundedness follow from \eqref{equ:aaa}
and \eqref{eq:ode_positive_denominator}.

For $0<\gamma<1$ and $\alpha\geq1$, we have
$C_\alpha\leq1$ and $n_3\geq1-s$ by
\eqref{eq:scalar_clock_identity}.
The estimate in Appendix~\ref{app:alphageq1} gives
\[
\frac{\mathrm d}{\mathrm d\tau}
\log\big(C_\gamma e^{-(\alpha-\gamma)\tau}\big)
\leq (1-\gamma)e^{-(\alpha-\gamma)\tau}
-(\alpha-\gamma)
<1-\alpha\leq0,\quad \tau>0.
\]
Hence $C_\gamma e^{-(\alpha-\gamma)\tau_t}<1$ for $t<T$,
and \eqref{eq:portfolio_myopic_bound} follows from
\eqref{eq:scalar_portfolio_proof}.
\Halmos

\subsection{Proof of Theorem~\ref{prop:decrease}}
\label{app:decrease}

We first introduce some notation and identities used in this and the following proofs. Recall that $s=\zeta(T)(T-t)/\sigma^2$. Here and below, $\gamma$ is fixed and primes denote
derivatives with respect to $s$ for fixed $\alpha$.
To indicate the dependence on $\alpha$, we write $n_i(s;\alpha)$, $i=1,2,3$, and $C_\gamma(s;\alpha)=1+(1-\gamma)n_2(s;\alpha)$, $C_\alpha(s;\alpha)=1+(1-\alpha)n_2(s;\alpha)$. The time change satisfies $\tau'(s;\alpha)=\frac{C_\gamma(s;\alpha)}{\gamma n_3(s;\alpha)}$.
Let
\[
\delta=\gamma-\alpha,\quad
P(s;\alpha)=\frac{\sigma^2a(t;\alpha)}{1-s},\quad
Q(s;\alpha)=-\frac{\delta n_2(s;\alpha)}{n_3(s;\alpha)}.
\]
Then the equilibrium risky-asset fraction is given by
\[
\overbar\pi_t=\frac{\bbeta_t}{\sigma^2}(1-s)P(s;\alpha).
\]

By \eqref{eq:scalar_normalized_system}, \eqref{eq:n1n3},
and \eqref{eq:scalar_portfolio_proof}, we obtain
\begin{equation}\label{eq:alpha_comparison_dynamics}
\begin{aligned}
&P'(s;\alpha)
=P(s;\alpha)^2+\delta\tau'(s;\alpha)^2e^{\delta\tau(s;\alpha)},\quad Q'(s;\alpha)=-Q(s;\alpha)^2-\gamma\delta\tau'(s;\alpha)^2e^{\delta\tau(s;\alpha)},\\
&\frac{\tau''(s;\alpha)}{\tau'(s;\alpha)}
=P(s;\alpha)-Q(s;\alpha),
\end{aligned}
\end{equation}
with initial conditions $P(0;\alpha)=\tau'(0;\alpha)=\frac{1}{\gamma}$, $
Q(0;\alpha)=\tau(0;\alpha)=0$. And the first equation follows by differentiating the identity
\begin{equation}\label{eq:PQ_identity}
\frac{P(s;\alpha)+Q(s;\alpha)}{\tau'(s;\alpha)}
=\gamma+(1-\gamma)e^{\delta\tau(s;\alpha)}
\end{equation}
with respect to $s$ and using the other two equations.

For $i=1,2$, we write
\[
P_i(s)=P(s;\alpha_i),\quad Q_i(s)=Q(s;\alpha_i),\quad
\tau_i(s)=\tau(s;\alpha_i),\quad \delta_i=\gamma-\alpha_i.
\]
Since $\alpha_2<\alpha_1$, we have $\delta_2>\delta_1$.
It follows from \eqref{eq:alpha_comparison_dynamics} that $P_2'(0)>P_1'(0),$ and $Q_2'(0)<Q_1'(0)$. We consider the following two cases.

\medskip\noindent
\emph{Case 1. $\alpha_2\leq\gamma$.}

We first show that $P_2(s)>P_1(s)$ and $Q_2(s)<Q_1(s)$ for all $s\in(0,\rho_T]$.
Both inequalities hold for sufficiently small $s>0$.
Suppose that one of them first becomes an equality at some $s_0\in(0,\rho_T]$.
By the last equation in \eqref{eq:alpha_comparison_dynamics},
\[
\tau_2'(s)\geq\tau_1'(s)>0,\quad
\tau_2(s)\geq\tau_1(s)\geq0,\quad s\in[0,s_0].
\]
Since $\delta_2>\delta_1$ and $\delta_2\geq0$, we have
\[
\delta_2\tau_2'(s)^2e^{\delta_2\tau_2(s)}
>\delta_1\tau_1'(s)^2e^{\delta_1\tau_1(s)},
\quad s\in[0,s_0].
\]
If $P_2(s_0)=P_1(s_0)$, the first equation in \eqref{eq:alpha_comparison_dynamics} gives
$P_2'(s_0)>P_1'(s_0)$. Similarly, if $Q_2(s_0)=Q_1(s_0)$, the second equation gives
$Q_2'(s_0)<Q_1'(s_0)$.
Both contradict the definition of $s_0$. Hence $P_2(s)>P_1(s)$ for all $s\in(0,\rho_T]$.

\medskip\noindent
\emph{Case 2. $\gamma<\alpha_2<\alpha_1$.}

By Propositions~\ref{prop:alphageq1} and~\ref{prop:alpha<1}, the equilibrium ODE system is solvable for every $\alpha\in[\alpha_2,\alpha_1]$. In this case, $(\alpha-\gamma)e^{-(\alpha-\gamma)\tau}$ need not be monotone in $\alpha$ for fixed $\tau>0$.
We therefore compare the solutions in integral form.

For $\alpha\in[\alpha_2,\alpha_1]$, let
$h(s;\alpha)=(\alpha-\gamma)\tau(s;\alpha)=-\delta\tau(s;\alpha)$.
Since $h(s;\alpha)$ is strictly increasing in $s$, we denote its inverse by $s(h;\alpha)$.
Multiplying the first equation in \eqref{eq:alpha_comparison_dynamics} by
$\gamma\exp\{-\int_0^sP(v;\alpha)\,\rd v\}$ and integrating, we obtain, using the last equation in \eqref{eq:alpha_comparison_dynamics} and the change of variable $u=h(v;\alpha)$,
\begin{equation}\label{eq:P_integral_comparison}
\gamma P(s;\alpha)\exp\left\{-\int_0^sP(v;\alpha)\,\rd v\right\}
=1-\int_0^{h(s;\alpha)}
\exp\left\{-u-\int_0^{s(u;\alpha)}Q(v;\alpha)\,\rd v\right\}\rd u.
\end{equation}
To compare the right-hand side of \eqref{eq:P_integral_comparison}, we first examine how $s(h;\alpha)$ and $\int_0^{s(h;\alpha)}Q(v;\alpha)\,\rd v$ vary with $\alpha$ for fixed $h$.

\smallskip\noindent
\emph{Step 1. Comparison at fixed $h$.}

In this step, all partial derivatives with respect to $\alpha$ are taken at fixed $h$, with $s=s(h;\alpha)$. Primes still denote derivatives with respect to $s$ for fixed $\alpha$. These derivatives are justified by smooth dependence on $\alpha$ and the fact that $\partial h(s;\alpha)/\partial s=-\delta\tau'(s;\alpha)>0$.

By \eqref{eq:PQ_identity} and \eqref{eq:alpha_comparison_dynamics},
\[
\frac{P(s;\alpha)+Q(s;\alpha)}{\tau'(s;\alpha)}
=\gamma+(1-\gamma)e^{-h},\quad
\frac{\partial}{\partial h}\left(\frac{P(s;\alpha)}{\tau'(s;\alpha)}\right)
=-\frac{P(s;\alpha)Q(s;\alpha)}{\delta\tau'(s;\alpha)^2}-e^{-h}.
\]
The first identity implies
\[
\frac{\partial}{\partial\alpha}\left(\frac{Q(s;\alpha)}{\tau'(s;\alpha)}\right)
=-\frac{\partial}{\partial\alpha}\left(\frac{P(s;\alpha)}{\tau'(s;\alpha)}\right).
\]
Differentiating the second identity with respect to $\alpha$ and using $\partial\delta/\partial\alpha=-1$ and $\partial s(h;\alpha)/\partial h=-1/(\delta\tau'(s;\alpha))$, we obtain
\[
\frac{\rd}{\rd s}\left[
\frac{\partial}{\partial\alpha}\left(\frac{P(s;\alpha)}{\tau'(s;\alpha)}\right)\right]
=\frac{P(s;\alpha)Q(s;\alpha)}{\delta\tau'(s;\alpha)}
+\left[Q(s;\alpha)-P(s;\alpha)\right]
\frac{\partial}{\partial\alpha}\left(\frac{P(s;\alpha)}{\tau'(s;\alpha)}\right).
\]
By the last equation in \eqref{eq:alpha_comparison_dynamics}, $\tau'(s;\alpha)$ is an integrating factor. Since $P(0;\alpha)/\tau'(0;\alpha)=1$, integration gives
\[
\delta\tau'(s;\alpha)\frac{\partial}{\partial\alpha}
\left(\frac{P(s;\alpha)}{\tau'(s;\alpha)}\right)
=\int_0^sP(v;\alpha)Q(v;\alpha)\,\rd v.
\]

For any smooth function $f(s;\alpha)$, the chain rule yields
\[
\delta\frac{\rd}{\rd s}\left(\frac{\partial f(s;\alpha)}{\partial\alpha}\right)
=\delta\frac{\partial h(s;\alpha)}{\partial s}
\frac{\partial}{\partial\alpha}\left(f'(s;\alpha)\frac{\partial s(h;\alpha)}{\partial h}\right)
=f'(s;\alpha)+\delta\tau'(s;\alpha)\frac{\partial}{\partial\alpha}
\left(\frac{f'(s;\alpha)}{\tau'(s;\alpha)}\right).
\]
Applying this successively to $s$, $\log\tau'(s;\alpha)$, and $\int_0^sQ(v;\alpha)\,\rd v$, we obtain
\[
\begin{aligned}
&\delta\frac{\rd}{\rd s}\left(\frac{\partial s(h;\alpha)}{\partial\alpha}\right)
=1-\delta\frac{\partial}{\partial\alpha}\log\tau'(s;\alpha),\\
&\delta\frac{\rd^2}{\rd s^2}\left(\frac{\partial s(h;\alpha)}{\partial\alpha}\right)
=Q(s;\alpha)-P(s;\alpha)-2\int_0^sP(v;\alpha)Q(v;\alpha)\,\rd v,\\
&\delta\frac{\rd}{\rd s}\left[\frac{\partial}{\partial\alpha}
\int_0^sQ(v;\alpha)\,\rd v\right]
=Q(s;\alpha)-\int_0^sP(v;\alpha)Q(v;\alpha)\,\rd v.
\end{aligned}
\]
At $s=0$, we have $\partial s(h;\alpha)/\partial\alpha=0$ and
$\delta\frac{\rd}{\rd s}\left(\frac{\partial s(h;\alpha)}{\partial\alpha}\right)=1$.
Integrating and changing the order of integration yield
\[
\begin{aligned}
&\delta\frac{\partial s(h;\alpha)}{\partial\alpha}
=\int_0^s\left[1-(s-v)P(v;\alpha)\right]\left[1+(s-v)Q(v;\alpha)\right]\,\rd v,\\
&\delta\frac{\partial}{\partial\alpha}\int_0^{s(h;\alpha)}Q(v;\alpha)\,\rd v
=\int_0^s\left[1-(s-v)P(v;\alpha)\right]Q(v;\alpha)\,\rd v.
\end{aligned}
\]

We now determine the signs of these two integrals. Since $\delta<0$, \eqref{eq:alpha_comparison_dynamics} gives $P'(s;\alpha)<P(s;\alpha)^2$. By Proposition~\ref{prop:portfolio_bounds}, $P(s;\alpha)>0$. Thus, integrating $(1/P(s;\alpha))'>-1$ gives, for $0<s\leq\gamma$,
\[
\frac{1}{P(v;\alpha)}>\gamma-v\geq s-v,\quad 0<v\leq s.
\]
Moreover, $Q(v;\alpha)>0$ for $v>0$, since $Q(0;\alpha)=0$ and the second equation in \eqref{eq:alpha_comparison_dynamics} gives $Q'(v;\alpha)>0$ whenever $Q(v;\alpha)=0$.
Hence both integrals are strictly positive. Since $\delta<0$, we conclude that
\[
\frac{\partial s(h;\alpha)}{\partial\alpha}<0,\quad
\frac{\partial}{\partial\alpha}\int_0^{s(h;\alpha)}Q(v;\alpha)\,\rd v<0
\]
whenever $0<s(h;\alpha)\leq\gamma$.

\smallskip\noindent
\emph{Step 2. Comparison at fixed $s$.}

Fix $0<s\leq\min\{\gamma,\rho_T\}$.
Since $\partial s(h;\alpha)/\partial h>0$ and $\partial s(h;\alpha)/\partial\alpha<0$ at $h=h(s;\alpha)$, implicit differentiation gives $\partial h(s;\alpha)/\partial\alpha>0$.
Consequently,
\[
s(u;\alpha)\leq s\leq\gamma,\quad
0<u\leq h(s;\alpha_2),\quad \alpha\in[\alpha_2,\alpha_1].
\]
By Step~1, for each such $u$, the integral $\int_0^{s(u;\alpha)}Q(v;\alpha)\,\rd v$ is strictly decreasing in $\alpha$.
Thus both the upper limit and the integrand of the outer integral in \eqref{eq:P_integral_comparison} are strictly increasing in $\alpha$.
It follows that
\[
P_1(s)\exp\left\{-\int_0^sP_1(v)\,\rd v\right\}
<P_2(s)\exp\left\{-\int_0^sP_2(v)\,\rd v\right\}.
\]
Since each side is the negative derivative of the corresponding exponential, integration from $0$ to $s$ gives
\[
\exp\left\{-\int_0^sP_1(v)\,\rd v\right\}
>\exp\left\{-\int_0^sP_2(v)\,\rd v\right\}.
\]
Combining the two inequalities gives $P_1(s)<P_2(s)$, which proves \eqref{eq:portfolio_alpha_comparison}.
\Halmos

\subsection{Proof of Theorem~\ref{prop:ambiguity_adjustment}}
\label{app:ambiguity_adjustment}

Retain the notation of Appendix~\ref{app:decrease}.

The following lemma will be used in this proof and Appendix~\ref{app:portfolio_posterior_variance}.

\begin{lemma}\label{lem:turning_points}
For $0\leq s<\min\{1,s_\infty\}$, consider either of the following choices of $W(s;\alpha)$.
\[
\begin{array}{lll}
\mathrm{Case (i)} & W(s;\alpha)=P(s;\alpha)-P(s;\gamma), & \gamma>1,\ \alpha\ne\gamma,\\
\mathrm{Case (ii)} & W(s;\alpha)=P(s;\alpha), & 0<\gamma<\alpha<1\ \text{or}\ \alpha<1<\gamma.
\end{array}
\]
Let $H(s;\alpha)=(1-s)|W(s;\alpha)|$. Then $H'(0+;\alpha)>0$, and $H'(s;\alpha)/W(s;\alpha)^2$ either decreases strictly throughout the interior of the interval or first decreases strictly and then increases strictly.

If $\alpha<1$, then $H(s;\alpha)\to\infty$ as $s\uparrow L(\alpha,\gamma)$. In this case, if $H'(s;\alpha)<0$ at some point, then $H'(s;\alpha)$ has exactly two zeros, with successive signs $+,-,+$. Otherwise, $H(s;\alpha)$ is strictly increasing.
\end{lemma}

\proof{\bf Proof.}
Let $R(s;\alpha)=\delta\tau'(s;\alpha)^2e^{\delta\tau(s;\alpha)}$. Since $P(s;\alpha)-W(s;\alpha)$ is either $P(s;\gamma)=1/(\gamma-s)$ or zero, \eqref{eq:alpha_comparison_dynamics} gives
\[
W'(s;\alpha)=\left[2P(s;\alpha)-W(s;\alpha)\right]W(s;\alpha)+R(s;\alpha).
\]
In case~(i), $W(0;\alpha)=0$, so $W(s;\alpha)$ has the sign of $\delta$ for $s>0$ and $H'(0+;\alpha)=|\delta|/\gamma^2$. In case~(ii), $W(s;\alpha)>0$ by Proposition~\ref{prop:portfolio_bounds} and $H'(0+;\alpha)=(1-\alpha)/\gamma^2$.

To determine the number of zeros of $H'(s;\alpha)$, we consider $H'(s;\alpha)/W(s;\alpha)^2$. For $s>0$, we have
\[
\frac{\rd}{\rd s}\left[\frac{H'(s;\alpha)}{W(s;\alpha)^2}\right]
=-(1-s)\operatorname{sgn}(W(s;\alpha))\left(\frac{1}{W(s;\alpha)}\right)''.
\]
To determine the sign of the second derivative, let
\[
\Phi(s;\alpha)=\frac{W'(s;\alpha)}{W(s;\alpha)}-\frac{R'(s;\alpha)}{2R(s;\alpha)},\quad
\Psi(s;\alpha)=\frac{\gamma+\alpha}{2}+(\gamma-1)e^{\delta\tau(s;\alpha)}.
\]
Using $R'(s;\alpha)/R(s;\alpha)=2[P(s;\alpha)-Q(s;\alpha)]+\delta\tau'(s;\alpha)$ together with~\eqref{eq:alpha_comparison_dynamics} and~\eqref{eq:PQ_identity}, we obtain
\[
\Phi'(s;\alpha)=\left[2P(s;\alpha)-2W(s;\alpha)-\Phi(s;\alpha)\right]\Phi(s;\alpha)
-\frac{\delta}{2}\tau'(s;\alpha)^2\Psi(s;\alpha).
\]
By
\[
\begin{aligned}
\left(\frac{P(s;\alpha)}{W(s;\alpha)}\right)'
&=-\left[P(s;\alpha)-W(s;\alpha)\right]
\left[\frac{P(s;\alpha)}{W(s;\alpha)}
+\frac{R(s;\alpha)}{W(s;\alpha)^2}\right],\\
\left(\frac{R(s;\alpha)}{W(s;\alpha)^2}\right)'
&=-2\Phi(s;\alpha)\frac{R(s;\alpha)}{W(s;\alpha)^2},
\end{aligned}
\]
we can obtain
\[
\begin{aligned}
\left(\frac{1}{W(s;\alpha)}\right)''
&=\frac{2R(s;\alpha)}{W(s;\alpha)^2}\Phi(s;\alpha)
+2\left[P(s;\alpha)-W(s;\alpha)\right]
\left[\frac{P(s;\alpha)}{W(s;\alpha)}+\frac{R(s;\alpha)}{W(s;\alpha)^2}\right],\\
\left(\frac{1}{W(s;\alpha)}\right)'''
&=-\frac{R(s;\alpha)}{W(s;\alpha)^2}
\left[6\Phi(s;\alpha)^2+\delta\tau'(s;\alpha)^2\Psi(s;\alpha)\right].
\end{aligned}
\]

In case~(i), $s\Phi(s;\alpha)\to1$ as $s\downarrow0$ since $W'(0;\alpha)=R(0;\alpha)\ne0$. If $\delta<0$ in this case, then $\Psi(s;\alpha)>0$, so the equation for $\Phi(s;\alpha)$ gives $\Phi(s;\alpha)>0$ throughout. Since $W(s;\alpha)<0$ and $R(s;\alpha)<0$, the second derivative of $1/W(s;\alpha)$ is negative. Hence $H'(s;\alpha)/W(s;\alpha)^2$ is strictly decreasing.

In all remaining cases, $W(s;\alpha)>0$ and $\Psi(s;\alpha)$ is strictly increasing since $(\gamma-1)\delta>0$. We have $\Phi(s;\alpha)/\delta>0$ for sufficiently small positive $s$, since $\delta>0$ in the remaining part of case~(i) and $\Phi(0;\alpha)/\delta=1/(2\gamma)$ in case~(ii). By the integrating factor method, $\Phi(s;\alpha)/\delta$ remains positive as long as $\Psi(s;\alpha)\leq0$. Thus the second derivative of $1/W(s;\alpha)$ is positive near zero and wherever $\Psi(s;\alpha)\leq0$.

At any zero of this second derivative, $\Psi(s;\alpha)>0$. The third derivative is then strictly negative. Indeed, this is immediate if $\delta>0$, while if $\delta<0$, we are in case~(ii) and the second derivative vanishes only when $\Phi(s;\alpha)=0$. Hence the second derivative has at most one zero, at which it changes sign from positive to negative. This proves the assertion about $H'(s;\alpha)/W(s;\alpha)^2$.

Suppose $\alpha<1$. By Lemmas~\ref{lem:scalar_reduction} and~\ref{lem:L}, $L(\alpha,\gamma)<1$ and $\tau(s;\alpha)\to\infty$ as $s\uparrow L(\alpha,\gamma)$. If $\gamma>1$, then $\delta>0$ and the Cauchy--Schwarz inequality gives
\[
P(s;\alpha)\geq\frac1\gamma+\delta\int_0^s\tau'(v;\alpha)^2\,\rd v
\geq\frac1\gamma+\frac{\delta\tau(s;\alpha)^2}{s}.
\]
If $\gamma<1$, then $P(s;\alpha)\geq C_\alpha(s;\alpha)/n_3(s;\alpha)\geq1/n_3(s;\alpha)$ by~\eqref{eq:scalar_portfolio_proof}, and $n_3(s;\alpha)\to0$ by Step~1 of Appendix~\ref{app:lemL}. Thus $H(s;\alpha)\to\infty$ in both cases, since $P(s;\gamma)$ is bounded when $\gamma>1$.

The preceding result gives at most two zeros of $H'(s;\alpha)$. If $H'(s;\alpha)$ is negative somewhere, it must become positive again since $H(s;\alpha)\to\infty$. Then, by $H'(0+;\alpha)>0$, we have the stated sign changes. Otherwise, $H(s;\alpha)$ is strictly increasing.
\Halmos

Since both allocations are proportional to $\bbeta_t$, it suffices to consider $\bbeta_t>0$.
Fix $t<T$ and apply the preceding results on the remaining investment horizon $[t,T]$ with initial variance $\zeta(t)$.
Since $s=\zeta(t)(T-t)/[\sigma^2+\zeta(t)(T-t)]$ is strictly increasing in $\zeta(t)$, we study the monotonicity of both adjustments with respect to $s$ over the common solvability region $0<s<\min\{1,\gamma,s_\infty\}$.

\smallskip\noindent
\emph{Step 1. The relative adjustment and part~(i).}

By~\eqref{eq:expected_utility_coefficient}, $P(s;\gamma)=1/(\gamma-s)$ and
\[
\pi_t^{\mathrm{EU}}=\frac{\bbeta_t}{\sigma^2}\frac{1-s}{\gamma-s},\quad
\frac{\overbar\pi_t-\pi_t^{\mathrm{EU}}}{\pi_t^{\mathrm{EU}}}=(\gamma-s)P(s;\alpha)-1.
\]
The relative adjustment and the absolute gap vanish when $\alpha=\gamma$. Otherwise, since $s<\gamma$, the relative adjustment has the sign of $\delta$ by Theorem~\ref{prop:decrease}. By~\eqref{eq:alpha_comparison_dynamics},
\[
\frac{\rd}{\rd s}\left[(\gamma-s)P(s;\alpha)-1\right]
=P(s;\alpha)\left[(\gamma-s)P(s;\alpha)-1\right]
+\delta(\gamma-s)\tau'(s;\alpha)^2e^{\delta\tau(s;\alpha)}.
\]
Both terms have the sign of $\delta$, so the magnitude of the relative adjustment increases strictly. For $0<\gamma\leq1$, $\pi_t^{\mathrm{EU}}$ is positive and nondecreasing. Hence its product with the magnitude of the relative adjustment increases strictly. This proves part~(i).

\smallskip\noindent
\emph{Step 2. Proof of part~(ii).}

For $\gamma>1$, let $G(s;\alpha)\triangleq(1-s)\left[P(s;\alpha)-P(s;\gamma)\right]$,
so that
\[
|\overbar\pi_t-\pi_t^{\mathrm{EU}}|
=\frac{\bbeta_t}{\sigma^2}|G(s;\alpha)|.
\]
Suppose $\alpha\geq1$ and $\alpha\ne\gamma$. By Step~1, $G(0;\alpha)=0$ and $|G(s;\alpha)|>0$ for $s\in(0,1)$.
Since $(1-s)P(s;\gamma)\to0$ as $s\uparrow1$, we also need to prove that $(1-s)P(s;\alpha)\to0$.

For $\alpha>1$, Appendix~\ref{app:alphageq1} gives $s_\infty>1$. Thus $P(s;\alpha)$ remains finite as $s\uparrow1$.

For $\alpha=1$, we have $n_3(s;1)=1-s$ and $\tau(s;1)\to\infty$ as $s\uparrow1$.
By \eqref{eq:scalar_reduction},
\[
\frac{C_\gamma'(s;1)}{\tau'(s;1)}
=\gamma-\big[\gamma+(\gamma-1)e^{(\gamma-1)\tau(s;1)}\big]
C_\gamma(s;1).
\]
Solving this linear equation and applying L'H\^opital's rule, we obtain
\[
C_\gamma(s;1)e^{(\gamma-1)\tau(s;1)}
=\frac{e+\gamma\int_0^{\tau(s;1)}
\exp\{\gamma u+e^{(\gamma-1)u}\}\,\rd u}
{\exp\{\tau(s;1)+e^{(\gamma-1)\tau(s;1)}\}}
\longrightarrow\frac{\gamma}{\gamma-1}
\]
as $s\uparrow1$.
It follows from \eqref{eq:scalar_portfolio_proof} that
\[
(1-s)P(s;1)
=1-\frac{\gamma-1}{\gamma}
C_\gamma(s;1)e^{(\gamma-1)\tau(s;1)}
\longrightarrow0.
\]
Thus $|G(s;\alpha)|\to0$ as $s\uparrow1$. In case~(i) of Lemma~\ref{lem:turning_points}, $H(s;\alpha)=|G(s;\alpha)|$ is positive on $(0,1)$ and vanishes at both endpoints by continuous extension. Since $H'(0+;\alpha)>0$, the monotonicity of $H'(s;\alpha)/W(s;\alpha)^2$ established in the lemma implies that $H'(s;\alpha)$ changes sign exactly once, from positive to negative. This proves part~(ii).

\smallskip\noindent
\emph{Step 3. Proof of part~(iii).}

Fix $\gamma>1$ and suppose $\alpha<1$. By Step~1, $G(s;\alpha)>0$ for $0<s<L(\alpha,\gamma)$. Thus $H(s;\alpha)=G(s;\alpha)$ in case~(i) of Lemma~\ref{lem:turning_points}. It remains to show that $G'(s;\alpha)<0$ at some interior point when $\alpha$ is sufficiently close to $1$ from below.

By part~(ii), we can choose $s_*\in(0,1)$ such that $G'(s_*;1)<0$. Since $n_3(s;1)=1-s>0$ on $[0,s_*]$, continuous dependence on $\alpha$ in~\eqref{eq:scalar_normalized_system} ensures that the solution exists on $[0,s_*]$ and $G'(s_*;\alpha)<0$ for all $\alpha$ sufficiently close to $1$ from below. The result follows since the magnitude of the ambiguity adjustment is $|\bbeta_t|G(s;\alpha)/\sigma^2$ and $s$ is strictly increasing in $\zeta(t)$.
\Halmos

\subsection{Proof of Theorem~\ref{prop:portfolio_posterior_variance}}
\label{app:portfolio_posterior_variance}

For fixed $t<T$ and $\bbeta_t>0$, $\overbar\pi_t=\bbeta_t F(s;\alpha)/\sigma^2$, where $F(s;\alpha)=(1-s)P(s;\alpha)$. Since $s$ increases strictly with $\zeta(t)$, it suffices to study $F(s;\alpha)$ on $0<s<\min\{1,s_\infty\}$.

By \eqref{eq:alpha_comparison_dynamics},
\begin{equation}\label{eq:portfolio_variance_derivative}
F'(s;\alpha)
=(1-s)\left[
P(s;\alpha)\left(P(s;\alpha)-\frac{1}{1-s}\right)
+\delta\tau'(s;\alpha)^2e^{\delta\tau(s;\alpha)}
\right].
\end{equation}

\smallskip\noindent
\emph{Proof of part~(i).}

Suppose $\alpha\geq1$. If $\gamma=\alpha=1$, then $F(s;1)\equiv1$ by~\eqref{eq:expected_utility_coefficient}. We henceforth assume $(\gamma,\alpha)\ne(1,1)$.

By \eqref{eq:scalar_portfolio_proof},
\[
P(s;\alpha)=\frac{C_\alpha(s;\alpha)}{n_3(s;\alpha)}
-(\gamma-1)\tau'(s;\alpha)e^{\delta\tau(s;\alpha)}.
\]
Since $C_\alpha(s;\alpha)\leq1$ and $n_3(s;\alpha)\geq1-s$ by~\eqref{eq:scalar_clock_identity}, substitution into \eqref{eq:portfolio_variance_derivative} yields
\begin{equation}\label{eq:portfolio_variance_upper}
\begin{aligned}
\frac{F'(s;\alpha)}{1-s}
&=P(s;\alpha)\left[
\frac{C_\alpha(s;\alpha)}{n_3(s;\alpha)}
-\frac{1}{1-s}\right]
-\tau'(s;\alpha)e^{\delta\tau(s;\alpha)}D(s;\alpha)\leq-\tau'(s;\alpha)e^{\delta\tau(s;\alpha)}D(s;\alpha),
\end{aligned}
\end{equation}
where $D(s;\alpha)\triangleq(\gamma-1)P(s;\alpha)-\delta\tau'(s;\alpha)$. It remains to show that $D(s;\alpha)>0$ for $s>0$.

By \eqref{eq:PQ_identity},
\[
Q(s;\alpha)+(\gamma-1)\tau'(s;\alpha)e^{\delta\tau(s;\alpha)}
=\gamma\tau'(s;\alpha)-P(s;\alpha).
\]
Along with \eqref{eq:alpha_comparison_dynamics}, we obtain
\begin{equation}\label{eq:portfolio_variance_R}
\begin{aligned}
D'(s;\alpha)
&=(\gamma-1)P'(s;\alpha)-\delta\tau''(s;\alpha)=P(s;\alpha)D(s;\alpha)
+\delta\tau'(s;\alpha)\big[\gamma\tau'(s;\alpha)-P(s;\alpha)\big]\\
&=\left[P(s;\alpha)-\gamma\tau'(s;\alpha)\right]D(s;\alpha)
+\left[(\gamma-1)^2+\alpha-1\right]P(s;\alpha)\tau'(s;\alpha).
\end{aligned}
\end{equation}
Since $D(0;\alpha)={(\alpha-1)}/{\gamma}\geq0$, and the inhomogeneous term in \eqref{eq:portfolio_variance_R} is strictly positive, this linear equation implies that $D(s;\alpha)>0$ for all $s>0$.
From \eqref{eq:portfolio_variance_upper}, it follows that $F'(s;\alpha)<0$, proving part~(i).

\smallskip\noindent
\emph{Proof of part~(ii).}

Suppose $\alpha<1$ and $\alpha\leq\gamma\leq1$. Since $\alpha\leq\gamma$, solvability on $[t,T]$ for $(\gamma,\alpha)$ implies solvability for $(\gamma,\gamma)$ by Corollary~\ref{cor:unified_solvability}. If $\alpha<\gamma$, the ambiguity adjustment is positive and strictly increasing by Theorem~\ref{prop:ambiguity_adjustment}(i), while $\pi_t^{\mathrm{EU}}$ is nondecreasing. If $\alpha=\gamma<1$, then $\overbar\pi_t=\pi_t^{\mathrm{EU}}$ is strictly increasing by~\eqref{eq:expected_utility_coefficient}. This proves part~(ii).

\smallskip\noindent
\emph{Proof of part~(iii).}

Finally, suppose $0<\gamma<\alpha<1$ or $\alpha<1<\gamma$. In case~(ii) of Lemma~\ref{lem:turning_points}, $H(s;\alpha)=F(s;\alpha)$. Fix $s_0\in(0,1)$. By part~(i), $F'(s_0;1)<0$. As in Step~3 of Appendix~\ref{app:ambiguity_adjustment}, continuous dependence on $\alpha$ gives $F'(s_0;\alpha)<0$ for all $\alpha$ sufficiently close to $1$ from below. Part~(iii) follows from the lemma.
\Halmos

\end{appendices}

\setlength{\bibsep}{2pt}
\bibliographystyle{abbrvnat} 
\bibliography{reference}

@article{CherbonnierGollier2015,
  author  = {Cherbonnier, Fr{\'e}d{\'e}ric and Gollier, Christian},
  title   = {Decreasing aversion under ambiguity},
  journal = {Journal of Economic Theory},
  year    = {2015},
  volume  = {157},
  pages   = {606--623},
}

@article{BaillonPlacido2019,
  author  = {Baillon, Aur{\'e}lien and Placido, L{\ae}titia},
  title   = {Testing constant absolute and relative ambiguity aversion},
  journal = {Journal of Economic Theory},
  year    = {2019},
  volume  = {181},
  pages   = {309--332},
}

@article{BergerBosetti2020,
  author  = {Berger, Lo{\"i}c and Bosetti, Valentina},
  title   = {Characterizing ambiguity attitudes using model uncertainty},
  journal = {Journal of Economic Behavior \& Organization},
  year    = {2020},
  volume  = {180},
  pages   = {621--637},
}

@article{samuelson1969lifetime,
  title={Lifetime Portfolio Selection by Dynamic Stochastic Programming},
  author={Samuelson, Paul},
  journal={The Review of Economics and Statistics},
  volume={51},
  number={3},
  pages={239--246},
  year={1969},
  publisher={MIT Press}
}

@article{merton1971optimum,
  title={Optimum consumption and portfolio rules in a continuous-time model},
  author={Merton, Robert C},
  journal={Journal of Economic Theory},
  volume={3},
  number={4},
  pages={373--413},
  year={1971},
  publisher={Elsevier}
}

@article{merton1969lifetime,
  title={Lifetime Portfolio Selection under Uncertainty: The Continuous-Time Case},
  author={Merton, Robert C},
  journal={The Review of Economics and Statistics},
  volume={51},
  number={3},
  pages={247--257},
  year={1969}
}

@article{hu2012time,
	author = {Hu, Ying and Jin, Hanqing and Zhou, Xun Yu},
	journal = {SIAM Journal on Control and Optimization},
	number = {3},
	pages = {1548--1572},
	publisher = {SIAM},
	title = {Time-inconsistent stochastic linear--quadratic control},
	volume = {50},
	year = {2012}}

@article{hu2017time,
	author = {Hu, Ying and Jin, Hanqing and Zhou, Xun Yu},
	journal = {SIAM Journal on Control and Optimization},
	number = {2},
	pages = {1261--1279},
	publisher = {SIAM},
	title = {Time-inconsistent stochastic linear-quadratic control: Characterization and uniqueness of equilibrium},
	volume = {55},
	year = {2017}}

@article{guan2024equilibrium,
  title={Equilibrium portfolio selection for smooth ambiguity preferences},
  author={Guan, Guohui and Liang, Zongxia and Xia, Jianming},
  journal={Mathematics of Operations Research},
  volume={50},
  number={2},
  pages={1042--1071},
  year={2025},
  publisher={INFORMS}
}

@book{KaratzasShreve1991,
  author    = {Karatzas, Ioannis and Shreve, Steven E.},
  title     = {Brownian Motion and Stochastic Calculus},
  edition   = {{\textcolor{green!55!black}{2nd}}},
  publisher = {Springer-Verlag},
  address   = {New York},
  year      = {1991}
}

@article{Lakner1995,
  title={Utility maximization with partial information},
  author={Lakner, Peter},
  journal={Stochastic Processes and their Applications},
  volume={56},
  number={2},
  pages={247--273},
  year={1995}
}

@article{Hata2018,
	author = {Hata, Hiroaki and Sheu, Shuenn-Jyi},
	journal = {Advances in Applied Probability},
	number = {1},
	pages = {131-153},
	title = {An optimal consumption and investment problem with partial information},
	volume = {50},
	year = {2018}}

@article{epstein2003recursive,
	author = {Epstein, Larry G and Schneider, Martin},
	journal = {Journal of Economic Theory},
	number = {1},
	pages = {1--31},
	publisher = {Elsevier},
	title = {Recursive multiple-priors},
	volume = {113},
	year = {2003}}

@article{bjork2017time,
  title={On time-inconsistent stochastic control in continuous time},
  author={Bj{\"o}rk, Tomas and Khapko, Mariana and Murgoci, Agatha},
  journal={Finance and Stochastics},
  volume={21},
  pages={331--360},
  year={2017},
  publisher={Springer}
}

@article{ellsberg1961risk,
  title={Risk, ambiguity, and the {Savage} axioms},
  author={Ellsberg, Daniel},
  journal={The Quarterly Journal of Economics},
  volume={75},
  number={4},
  pages={643--669},
  year={1961},
  publisher={MIT Press}
}

@article{bjork2010optimal,
	author = {Bj{\"o}rk, Tomas and Davis, Mark HA and Land{\'e}n, Camilla},
	journal = {Mathematical Methods of Operations Research},
	number = {2},
	pages = {371--399},
	publisher = {Springer},
	title = {Optimal investment under partial information},
	volume = {71},
	year = {2010}}

@article{Bis2019,
	author = {Bismuth, Alexis and Gu{\'e}ant, Olivier and Pu, Jiang},
	journal = {Mathematics and Financial Economics},
	number = {4},
	pages = {661-719},
	publisher = {Springer},
	title = {Portfolio choice, portfolio liquidation, and portfolio transition under drift uncertainty},
	volume = {13},
	year = {2019}}

@article{balter2021time,
	author = {Balter, Anne G and Mahayni, Antje and Schweizer, Nikolaus},
	journal = {European Journal of Operational Research},
	number = {2},
	pages = {643--657},
	publisher = {Elsevier},
	title = {Time-consistency of optimal investment under smooth ambiguity},
	volume = {293},
	year = {2021}}

@article{bauerle2024optimal,
  title={Optimal investment in ambiguous financial markets with learning},
  author={Bäuerle, Nicole and Mahayni, Antje},
  journal={European Journal of Operational Research},
  volume={315},
  number={1},
  pages={393--410},
  year={2024}
}

@article{Gollier11,
	author = {Gollier, Christian},
	journal = {The Review of Economic Studies},
	number = {4},
	pages = {1329-1344},
	publisher = {Oxford University Press},
	title = {Portfolio choices and asset prices: The comparative statics of ambiguity aversion},
	volume = {78},
	year = {2011}}

@article{Klibanoff05,
	author = {Klibanoff, Peter and Marinacci, Massimo and Mukerji, Sujoy},
	journal = {Econometrica},
	number = {6},
	pages = {1849-1892},
	publisher = {Wiley Online Library},
	title = {A smooth model of decision making under ambiguity},
	volume = {73},
	year = {2005}}

@article{cong2016pre,
  title={On pre-commitment aspects of a time-consistent strategy for a mean-variance investor},
  author={Cong, Fei and Oosterlee, Cornelis W},
  journal={Journal of Economic Dynamics and Control},
  volume={70},
  pages={178--193},
  year={2016},
  publisher={Elsevier}
}

@article{guan2022continuous,
  title={The continuous-time pre-commitment {KMM} problem in incomplete markets},
  author={Guan, Guohui and Liang, Zongxia and Song, Yilun},
  journal={The Annals of Applied Probability},
  volume={35},
  number={4},
  pages={2923--2966 },
  year={2025}
}

@article{yan2019open,
  title={Open-loop equilibrium strategy for mean--variance portfolio problem under stochastic volatility},
  author={Yan, Tingjin and Wong, Hoi Ying},
  journal={Automatica},
  volume={107},
  pages={211--223},
  year={2019},
  publisher={Elsevier}
}

@article{wang2025stochastic,
  title={On stochastic control problems with higher-order moments},
  author={Wang, Yike and Liu, Jingzhen and Bensoussan, Alain and Yiu, Ka-Fai Cedric and Wei, Jiaqin},
  journal={SIAM Journal on Control and Optimization},
  volume={63},
  number={3},
  pages={1560--1589},
  year={2025},
  publisher={SIAM}
}

@article{christensen2022moment,
  title={Moment-constrained optimal dividends: precommitment and consistent planning},
  author={Christensen, S{\"o}ren and Lindensj{\"o}, Kristoffer},
  journal={Advances in Applied Probability},
  volume={54},
  number={2},
  pages={404--432},
  year={2022},
  publisher={Cambridge University Press}
}

@article{zhou2000continuous,
  title={Continuous-time mean-variance portfolio selection: A stochastic {LQ} framework},
  author={Zhou, Xun Yu and Li, Duan},
  journal={Applied Mathematics and Optimization},
  volume={42},
  pages={19--33},
  year={2000},
  publisher={Springer}
}

@article{SG04,
	author = {Gilboa, Itzhak and Schmeidler, David},
	journal = {Journal of Mathematical Economics},
	number = {2},
	pages = {141-153},
	publisher = {Elsevier},
	title = {Maxmin expected utility with non-unique prior},
	volume = {18},
	year = {1989}}

@article{LongoMainini2018,
 author={Longo, M. and Mainini, A.},
 title={Welfare effects of information and rationality in portfolio decisions under parameter uncertainty},
 journal={Quantitative Finance},
 volume={18},
 number={12},
 pages={2035--2050},
 year={2018},
}

\end{document}